\documentclass[preprint,11pt,times]{elsarticle}

\usepackage{amssymb}
\usepackage{amsmath}
\usepackage{amsthm}

\usepackage{geometry}
\usepackage{setspace}
\newtheorem{theorem}{Theorem}[section]
\newtheorem{corollary}[theorem]{Corollary}
\newtheorem{lemma}[theorem]{Lemma}

\theoremstyle{definition}

\theoremstyle{remark}
\newtheorem{remark}[theorem]{Remark}
\newtheorem{example}[theorem]{Example}
\numberwithin{equation}{section}
\usepackage[colorlinks, linkcolor=blue, anchorcolor=blue, citecolor=blue]{hyperref}
\usepackage{color}

\begin{document}

\begin{frontmatter}



\title{Linear sums of three composition operators between weighted Bergman spaces} %% Article title

\author{Xiaohe Hu\fnref{label1}}
\ead{huxiaohe@htu.edu.cn}

\author{Cezhong Tong\fnref{label2}}
\ead{ctong@hebut.edu.cn}
%\author{Brett D. Wick\fnref{label2}}
%\ead{bwick@wustl.edu}

\author{Zicong Yang\fnref{label2}} %% Author name
\ead{zc25@hebut.edu.cn; zicongyang@126.com}

\author{Zehua Zhou\fnref{label3}}
\ead{zehuazhoumath@aliyun.com}

%\author{Zehua Zhou\fnref{label2}}
%\ead{zehuazhoumath@aliyun.com}
\affiliation[label1]{School of  Mathematics and Statistics, Henan Normal University, Xinxiang, 453007, China}
\affiliation[label2]{Department of Mathematics, Hebei University of Technology, Tianjin 300401, China}
\affiliation[label3]{School of Mathematics Tianjin University, Tianjin, 300354, China}
%\affiliation[label2]{Department of Mathematics, Washington University in Saint Louis, Saint Louis, MO USA 63130}
%\affiliation[label2]{School of Mathematics, Tianjin University, Tianjin, 300354, China}

%% Abstract
\begin{abstract}
We investigate boundedness, compactness and Schatten class ideal of linear sums of three composition operators acting between standard weighted Bergman spaces. Firstly, for analytic self-maps $\varphi_1, \varphi_2$ and $\varphi_3$ of the unit disk and nonzero coefficients satisfying $a_1+a_2+a_3=0$, we characterize the boundedness and compactness of $a_1C_{\varphi_1}+a_2C_{\varphi_2}+a_3C_{\varphi_3}$ from $A_{\alpha}^p$ to $A_{\alpha}^q$ for any $0<p,q<\infty$. On the Hilbert-Bergman space $A_{\alpha}^2$, we further obtain a complete characterization of Schatten $\mathcal{S}_p$ class membership for the full range $p\geq 1$. Besides, we also establish corresponding boundedness, compactness and Schatten class membership for the sum $C_{\varphi_1}-C_{\varphi_2}-C_{\varphi_3}$. Finally, we consider the remaining two cases: $C_{\varphi_1}-C_{\varphi_2}+bC_{\varphi_3}$ with $b\neq \pm 1$ and $a_1C_{\varphi_1}+a_2C_{\varphi_2}+a_3C_{\varphi_3}$ with $a_1+a_2+a_3\neq 0$ and $a_i+a_j\neq 0$ for $i\neq j$. In these two cases, we show that boundedness, compactness and Schatten class membership of the linear sum are equivalent to the corresponding properties of either a difference together with a single composition operator or of each individual composition operator, respectively.
\end{abstract}


%% Keywords

\end{frontmatter}


\section{Introduction}

Let $\mathbb{D}$ be the unit disk in the complex plane $\mathbb{C}$ and $H(\mathbb{D})$ be the space of all analytic functions on $\mathbb{D}$. For $\alpha>-1$ and $0<p<\infty$, the standard weighted Bergman space $A_{\alpha}^p(\mathbb{D})$ consists of all $f\in H(\mathbb{D})$ such that
\[
    \|f\|_p^p=\int_{\mathbb{D}}|f(z)|^p{\rm d}A_{\alpha}(z)<\infty,
\]
where ${\rm d}A_{\alpha}(z)=(\alpha+1)(1-|z|^2)^{\alpha}{\rm d}A(z)$ and ${\rm d}A$ is the normalized area measure on $\mathbb{D}$. Denote by $S(\mathbb{D})$ the set of analytic self-maps of $\mathbb{D}$. For $\varphi\in S(\mathbb{D})$, the composition operator $C_{\varphi}$ is defined by 
\[
    C_{\varphi}f=f\circ\varphi, \quad f\in H(\mathbb{D}).
\]
The theory of composition operators on classical analytic function spaces has been developed extensively, see for example \cite{CcMb, Sj}.

Besides the study of an individual composition operator, differences and, more generally, finite linear combinations of composition operators arise naturally in the study of the topological structure of spaces of composition operators. The investigation of such problems goes back to Shapiro and Sundberg \cite{SjSc}. On Bergman spaces, the study of compact differences $C_{\varphi}-C_{\psi}$ of two composition operators was initiated by Moorhouse \cite{Mj} on $A_{\alpha}^2(\mathbb{D})$. It was later extended by Choe et al. \cite{CbKhPi} to $A_{\alpha}^p$ in the unit ball, by Saukko \cite{Se, Se1} from $A_{\alpha}^p(\mathbb{D})$ to $A_{\alpha}^q(\mathbb{D})$, and by Koo and Wang \cite{KhWm} using joint Carleson measures. Recently, the boundedness and compactness of differences of two weighted composition operators on Bergman spaces were characterized by Choe et al. \cite{CbCkKhYj, CbCkKhYj1}. For further results about the study of differences of (weighted) composition operators in various settings, see \cite{CbKhSw, TcWbYz, YzZz} and references therein.

The situation is substantially different for linear combinations involving three or more composition operators. To the best of our knowledge, existing compactness results for three-term and general finite linear combinations are essentially formulated for operators acting on a fixed weighted Bergman space, see for example \cite{CbKhWm, CbKhWm1, GxWm, KqWm, KhWm1}. In particular, basic properties of linear combinations between different weighted Bergman spaces: $A_{\alpha}^p\to A_{\alpha}^q$, have not been systematically studied. The first purpose of the present paper is to fill this gap. We study the boundedness and compactness of linear sums of three composition operators between two possibly different standard weighted Bergman spaces: $A_{\alpha}^p\to A_{\alpha}^q$, for the full range $0<p,q<\infty$, and we investigate the corresponding Schatten class problem on $A_{\alpha}^2(\mathbb{D})$. 

Given $\varphi_1,\varphi_2,\varphi_3\in S(\mathbb{D})$, we first explain the coefficient structures that arise in the linear sum
\[
    a_1C_{\varphi_1}+a_2C_{\varphi_2}+a_3C_{\varphi_3},\quad a_1, a_2, a_3\in\mathbb{C}\backslash\{0\}.
\]
Up to multiplication by a nonzero scalar and a permutation of the symbols, it can be divided into the following four types:
\begin{itemize}
\item[(I)] $a_1+a_2+a_3=0$;
\item[(II)] $C_{\varphi_1}-C_{\varphi_2}-C_{\varphi_3}$;
\item[(III)] $C_{\varphi_1}-C_{\varphi_2}+bC_{\varphi_3},\quad b\neq \pm 1$;
\item[(IV)] $a_1+a_2+a_3\neq 0,\quad a_i+a_j\neq 0(i\neq j)$.
\end{itemize}
The first two cases exhibit the nontrivial cancellation phenomena and form the main part of the paper. The last two exhibit stronger rigidity and will be discussed separately in Section 6.

We first consider case (I). Its most familiar special example is the degenerate double difference
\begin{equation*}
C_{\varphi_1}-2C_{\varphi_2}+C_{\varphi_3}=(C_{\varphi_1}-C_{\varphi_2})-(C_{\varphi_2}-C_{\varphi_3}).
\end{equation*}
The result in \cite[Corollary]{KhWm1} shows that the compactness of such a double difference displays a rigidity phenomenon, i.e. compactness of the above double difference on $A_{\alpha}^p(\mathbb{D})$ cannot be produced by cancellation between two noncompact constituent differences, see also \cite[Corollary 5.1]{CbKhWm} and \cite[Corollary 5.3]{CbKhWm1}. A natural question is whether the rigidity of double differences still holds acting from $A_{\alpha}^p$ to $A_{\alpha}^q$ when $p\neq q$. In fact, Example 4.7 below constructs $\varphi_1,\varphi_2, \varphi_3\in S(\mathbb{D})$ such that $C_{\varphi_1}-C_{\varphi_2}$ and $C_{\varphi_2}-C_{\varphi_3}$ are bounded but noncompact from $A^1(\mathbb{D})$ to $A^4(\mathbb{D})$, whereas $C_{\varphi_1}-2C_{\varphi_2}+C_{\varphi_3}: A^1(\mathbb{D})\to A^4(\mathbb{D})$ is compact. Hence the cancellation of the double difference for $A_{\alpha}^p\to A_{\alpha}^q$ is genuinely different from that in the classical $p=q$ theory.

More generally, we consider
\[
    a_1C_{\varphi_1}+a_2C_{\varphi_2}+a_3C_{\varphi_3}, \quad a_1+a_2+a_3=0,
\]
and obtain a complete characterization of its boundedness and compactness from $A_{\alpha}^p(\mathbb{D})$ to $A_{\alpha}^q(\mathbb{D})$ for the full range $0<p,q<\infty$.

Before stating our main results, we need minimal notations. A positive Borel measure $\mu$ on $\mathbb{D}$ is called a $(p,q)$-Carleson measure for Bergman spaces if there exists a constant $C>0$ such that
\[
    \left(\int_{\mathbb{D}}|f(z)|^q{\rm d}\mu(z)\right)^{1/q}\leq C\|f\|_p,\quad \forall f\in A_{\alpha}^p(\mathbb{D}).
\]
The measure $\mu$ is vanishing $(p,q)$-Carleson if the embedding $A_{\alpha}^p(\mathbb{D})\hookrightarrow L^q(\mathbb{D},{\rm d}\mu)$ is compact. For $z,w\in\mathbb{D}$, let $\rho(z,w)$ and $\beta(z,w)$ denote the pseudo-hyperbolic distance and Bergman distance on $\mathbb{D}$, respectively, see Section 2.1 for details, and for $\varphi_1, \varphi_2, \varphi_3\in S(\mathbb{D})$, write 
\begin{equation*}
\rho_{i,j}(z)=\rho(\varphi_i(z),\varphi_j(z)),\quad \beta_{i,j}(z)=\beta(\varphi_i(z),\varphi_j(z)),\quad i,j=1,2,3.
\end{equation*}
For $r>0$ and $i=1,2,3$, let $G_{i,r}=\{z\in\mathbb{D}:\beta_{i,j}(z)<r, \beta_{i,k}(z)<r,\,j,k\neq i\}$ and $\chi_{i,r}$ be the characteristic function of $G_{i,r}$. Given a positive Borel measure $\mu$ on $\mathbb{D}$ and $\varphi\in S(\mathbb{D})$, the pull-back measure $\mu\circ\varphi^{-1}$ is defined by 
\[
    (\mu\circ\varphi^{-1})(E)=\mu(\varphi^{-1}(E))
\]
for any Borel set $E\subset\mathbb{D}$. With these notations, we now consider several pull-back measures on $\mathbb{D}$ associated with $\varphi_1, \varphi_2, \varphi_3$ and $\alpha$. Let
\begin{equation*}
\mu_q=\mu_{\varphi_1,q}+\mu_{\varphi_2,q}+\mu_{\varphi_3,q},
\end{equation*}
where 
\[
    \mu_{\varphi_i,q}=\left[(\rho_{i,j}^{2q}+\rho_{i,k}^{2q}){\rm d}A_{\alpha}\right]\circ\varphi_i^{-1},\quad i=1,2,3,\,\, j,k\neq i,
\]
and
\begin{equation*}
\sigma_{q,r}=\sigma_{\varphi_1,q,r}+\sigma_{\varphi_2,q,r}+\sigma_{\varphi_3,q,r},
\end{equation*}
where
\begin{equation*}
\sigma_{\varphi_i,q,r}=\left[\left(\frac{|a_1\varphi_1+a_2\varphi_2+a_3\varphi_3|}{1-|\varphi_i|^2}\right)^q\chi_{i,r}{\rm d}A_{\alpha}\right]\circ\varphi_i^{-1},\quad i=1,2,3.
\end{equation*}

\begin{theorem}\label{theorem1.1}
Let $\alpha>-1$, $0<p,q<\infty$ and $a_1, a_2, a_3\in \mathbb{C}\backslash \{0\}$ with $a_1+a_2+a_3=0$. Assume $\varphi_1, \varphi_2, \varphi_3\in S(\mathbb{D})$.
\begin{itemize}
\item[(1)] If $0<p\leq q<\infty$, then $a_1C_{\varphi_1}+a_2C_{\varphi_2}+a_3C_{\varphi_3}: A_{\alpha}^p(\mathbb{D})\to A_{\alpha}^q(\mathbb{D})$ is bounded (compact, resp.) if and only if $\mu_q$ and $\sigma_{q,r}$ are (vanishing, resp.) $(p,q)$-Carleson measures for some (or any) $r>0$.
\item[(2)] If $0<q<p<\infty$, then the following statements are equivalent.
\begin{itemize}
\item[(i)] $a_1C_{\varphi_1}+a_2C_{\varphi_2}+a_3C_{\varphi_3}: A_{\alpha}^p(\mathbb{D})\to A_{\alpha}^q(\mathbb{D})$ is bounded;
\item[(ii)] $a_1C_{\varphi_1}+a_2C_{\varphi_2}+a_3C_{\varphi_3}: A_{\alpha}^p(\mathbb{D})\to A_{\alpha}^q(\mathbb{D})$ is compact;
\item[(iii)] $\mu_q$ and $\sigma_{q,r}$ are $(p,q)$-Carleson measures;
\item[(iv)] $\mu_q$ and $\sigma_{q,r}$ are vanishing $(p,q)$-Carleson measures.
\end{itemize}
\end{itemize}
\end{theorem}

We next consider Schatten class membership. Suppose $\mathcal{H}$ is a separable Hilbert space and $T$ is compact on $\mathcal{H}$. For $0<p<\infty$, recall that $T$ belongs to the Schatten class $\mathcal{S}_p(H)$ if the sequence of its singular values belongs to $l^p$. We refer the reader to \cite{LdZk} for results about the Schatten class of $C_{\varphi}$ on weighted Bergman spaces. For the Hilbert-Schmidt property of the difference $C_{\varphi}-C_{\psi}$, see \cite{AsWz, CbHtKh}. Recently, Choe et al. \cite{CbCkKhPi} obtained a complete characterization of $C_{\varphi}-C_{\psi}\in \mathcal{S}_p(A_{\alpha}^2)$ for $p\geq 2$, together with a sufficient condition for $0<p<2$, see also \cite{DjTcYz, HxYz} for related Schatten class characterizations for the difference of weighted composition operators.

Recently, Choe et al. \cite{CbGxHtKhOsWm} studied Hilbert-Schmidt double differences of composition operators and revealed non-rigid cancellation phenomena. However, the Schatten class problem for finite linear combinations of composition operators remains much less understood. In particular, for the two-term difference case, necessary conditions are still missing for $p<2$. Motivated by this, we focus on the three-term case and obtain a complete characterization of $a_1C_{\varphi_1}+a_2C_{\varphi_2}+a_3C_{\varphi_3}\in \mathcal{S}_p(A_{\alpha}^2)$ for the full range $1\leq p<\infty.$ 

For a positive Borel measure $\mu$ on $\mathbb{D}$ and $t,r>0$, we set
\[
    \mathcal{M}_{r,t}(\mu)(z)=\frac{\mu(D(z,r))}{(1-|z|^2)^{t(2+\alpha)}},\quad z\in\mathbb{D}
\]
for the weighted averaging function of $\mu$, where $D(z,r)$ is the Bergman metric disk centered at $z$ with radius $r$, see Section 2.1 for details. For simplicity, denote by $\mathcal{M}_r(\mu):=\mathcal{M}_{r,1}(\mu)$. Let
\[
    {\rm d}\lambda(z)=\frac{{\rm d}A(z)}{(1-|z|^2)^2}
\]
be the M${\rm \ddot{o}}$bius invariant measure on $\mathbb{D}$. Our second main result is stated as follows.

\begin{theorem}\label{theorem1.2}
Let $\alpha>-1$, $1\leq p<\infty$ and $a_1, a_2, a_3\in \mathbb{C}\backslash\{0\}$ with $a_1+a_2+a_3=0$. Suppose $\varphi_1, \varphi_2, \varphi_3\in S(\mathbb{D})$. Then $a_1C_{\varphi_1}+a_2C_{\varphi_2}+a_3C_{\varphi_3}\in \mathcal{S}_p(A_{\alpha}^2)$ if and only if $\mathcal{M}_{r_1}(\mu_2+\sigma_{2,r})\in L^{\frac{p}{2}}(\mathbb{D},{\rm d}\lambda)$ for some (or any) $r, r_1>0$.
\end{theorem}

We now turn to the case (II). This case is motivated by an additive problem considered by  Moorhouse \cite{Mj}. Specifically, Moorhouse obtained conditions under which $C_{\varphi}-\sum_{i=1}^nC_{\varphi_i}$ is compact on $A_{\alpha}^2(\mathbb{D})$, or equivalently, under which a single composition operator can be expressed as a finite sum of composition operators modulo compact operators. See also \cite{CbKhWm, KhWm1} for the study of $C_{\varphi_1}-C_{\varphi_2}-C_{\varphi_3}$ on $A_{\alpha}^p(\mathbb{D})$. Previous work on such additive problems was again concerned only on a fixed Bergman space. Here, we obtain both boundedness and compactness criteria from $A_{\alpha}^p$ to $A_{\alpha}^q$ for all $0<p,q<\infty$, and we also obtain the corresponding Schatten class characterization.

For $r>0$ and $i,j\in \{1,2,3\}$ with $i\neq j$, denote by $B_{r}^{i,j}=\{z: \beta_{i,j}(z)<r\}$. And let 
\[
    \omega_{\varphi_i,q}=\big(\rho_{i,j}^q\cdot \rho_{i,k}^q{\rm d}A_{\alpha}\big)\circ\varphi_i^{-1},\quad i=1,2, 3,\,\, j,k\neq i,
\]
and 
\[
    \nu_{\varphi_i,q}^{i,j}=\big(\rho_{i,j}^q{\rm d}A_{\alpha}\big)\circ\varphi_i^{-1},\quad \tau_{\varphi_i,r}^{i,j}=\big(\chi_{B_r^{i,j}}{\rm d}A_{\alpha}\big)\circ\varphi_i^{-1},\quad i,j=1, 2, 3,\,\, i\neq j.
\]

Our results about $C_{\varphi_1}-C_{\varphi_2}-C_{\varphi_3}$ are stated as follows.

\begin{theorem}\label{theorem1.3}
Let $\alpha>-1$, $0<p,q<\infty$ and $\varphi_1, \varphi_2,\varphi_3\in S(\mathbb{D})$.
\begin{itemize}
\item[(1)] If $0<p\leq q<\infty$, then $C_{\varphi_1}-C_{\varphi_2}-C_{\varphi_3}: A_{\alpha}^p(\mathbb{D})\to A_{\alpha}^q(\mathbb{D})$ is bounded (compact, resp.) if and only if $\omega_{\varphi_1,q}$, $\nu_{\varphi_2,q}^{2,1}$, $\nu_{\varphi_3,q}^{3,1}$, $\tau_{\varphi_2, r}^{2,3}$ and $\tau_{\varphi_3,r}^{2,3}$ are all (vanishing, resp.) $(p,q)$-Carleson measures for some (or any) $r>0$.
\item[(2)] If $0<q<p<\infty$, then the following statements are equivalent.
\begin{itemize}
\item[(i)] $C_{\varphi_1}-C_{\varphi_2}-C_{\varphi_3}: A_{\alpha}^p(\mathbb{D})\to A_{\alpha}^q(\mathbb{D})$ is bounded;
\item[(ii)] $C_{\varphi_1}-C_{\varphi_2}-C_{\varphi_3}: A_{\alpha}^p(\mathbb{D})\to A_{\alpha}^q(\mathbb{D})$ is compact;
\item[(iii)] $\omega_{\varphi_1,q}$, $\nu_{\varphi_2,q}^{2,1}$, $\nu_{\varphi_3,q}^{3,1}$, $\tau_{\varphi_2,r}^{2,3}$ and $\tau_{\varphi_3,r}^{2,3}$ are all $(p,q)$-Carleson measures;
\item[(iv)] $\omega_{\varphi_1,q}$, $\nu_{\varphi_2,q}^{2,1}$, $\nu_{\varphi_3,q}^{3,1}$, $\tau_{\varphi_2,r}^{2,3}$ and $\tau_{\varphi_3,r}^{2,3}$ are all vanishing $(p,q)$-Carleson measures.
\end{itemize}
\end{itemize}
\end{theorem}

\begin{theorem}\label{theorem1.4}
Let $\alpha>-1$, $1\leq p<\infty$ and $\varphi_1, \varphi_2, \varphi_3\in S(\mathbb{D})$. Then $C_{\varphi_1}-C_{\varphi_2}-C_{\varphi_3}\in \mathcal{S}_p(A_{\alpha}^2)$ if and only if
\begin{equation*}
\mathcal{M}_{r}(\omega_{\varphi_1,2}+\nu_{\varphi_2,2}^{2,1}+\nu_{\varphi_3,2}^{3,1}+\tau_{\varphi_2,r}^{2,3}+\tau_{\varphi_3,r}^{2,3})\in L^{\frac{p}{2}}(\mathbb{D},{\rm d}\lambda)
\end{equation*}
for some (or any) $r>0$.
\end{theorem}

This paper is organized as follows. In Section 2, we collect some preliminary facts and auxiliary lemmas that will be used later. Section 3 establishes a necessary condition for boundedness and compactness of general three-term linear sums. Section 4 is devoted to the proof of Theorems 1.1 and 1.2. Some examples are also constructed to illustrate the non-rigid cancellation phenomena associated with the double differences from $A_{\alpha}^p$ to $A_{\alpha}^q$ with $p<q$. Theorems 1.3 and 1.4 are proved in Section 5. Section 6 treats the remaining two cases (III) and (IV), and establishes the corresponding rigidity results.

Throughout the paper, we use the same letter $C$ to denote a positive constant that may vary with occurrence but does not depend on the essential argument. For non-negative quantities $A$ and $B$, we write $A\lesssim B$ (or equivalently $B\gtrsim A$) if there exists an absolute constant $C>0$ such that $A\leq CB$. $A\simeq B$ means both $A\lesssim B$ and $B\lesssim A$.

\section{Preliminaries}

In this section, we recall some basic facts and present some auxiliary lemmas that will be used in the sequel.

\subsection{Pseudo-hyperbolic distance}

For $z,w\in\mathbb{D}$, the pseudo-hyperbolic distance is given by $\rho(z,w)=\left|\frac{z-w}{1-\overline{z}w}\right|$. Write $E(z,s)=\{w\in\mathbb{D}:\rho(z,w)<s\}$ for the pseudo-hyperbolic disk centered at $z$ with radius $s\in (0,1)$. It is known that
\begin{equation}\label{equa2.1}
A_{\alpha}(E(z,s))\simeq (1-|z|^2)^{\alpha+2}
\end{equation}
and 
\begin{equation}\label{equa2.2}
1-s<\frac{1-|z|^2}{|1-\overline{z}w|}<1+s \quad \text{and}\quad \frac{1-s}{1+s}<\frac{1-|w|^2}{1-|z|^2}<\frac{1+s}{1-s}
\end{equation}
for all $z,w\in\mathbb{D}$ with $\rho(z,w)<s$. Moreover,
\begin{equation}\label{equa2.3}
|1-\overline{a}z|\simeq |1-\overline{a}w|
\end{equation}
for all $a$, $z$ and $w$ in $\mathbb{D}$ with $\rho(z,w)<s$. Constant suppressed here is dependent only on $s$.

Besides, for $z,w\in\mathbb{D}$, the Bergman metric is given by 
\begin{equation*}
\beta(z,w)=\frac{1}{2}\log\frac{1+\rho(z,w)}{1-\rho(z,w)}.
\end{equation*}
Write $D(z,r)=\{w\in\mathbb{D}: \beta(z,w)<r\}$ for the Bergman metric disk with center $z\in\mathbb{D}$ and radius $r>0$. Clearly, $E(z,s)=D(z,r)$ when $s=\tanh(r)$. One can refer to \cite[Chapter 4]{Zk} for some details about Bergman metric and related inequalities.

According to \cite[Proposition 4.13]{Zk} and Cauchy's integral estimate, see also \cite[Lemma 2.1]{Ld}, there exists a constant $C=C(\alpha,r)>0$ such that
\begin{equation}\label{equa2.4}
|f^{(n)}(z)|^p\leq C\left(\frac{2}{s}\right)^{np}\frac{(n!)^p}{(1-|z|^2)^{2+\alpha+np}}\int_{D(z,r)}|f(w)|^p{\rm d}A_{\alpha}(w)
\end{equation}
for all $f\in A_{\alpha}^p(\mathbb{D})$ and $z\in\mathbb{D}$, where $s=\tanh(r/2)$. Using this standard estimate, one could obtain the following results, which are crucial for the study of differences and linear sums of composition operators.

\begin{lemma}{\cite{LmSe}}\label{lemma2.1}
Let $\alpha>-1$, $0<p<\infty$ and $r_1>r>0$. There exists a constant $C=C(\alpha,p,r,r_1)>0$ such that
\[
    |f(z)-f(w)|^p\leq C\frac{\rho^p(z,w)}{(1-|z|^2)^{2+\alpha}}\int_{D(z,r_1)}|f(\zeta)|^p{\rm d}A_{\alpha}(\zeta)
\]
for all $f\in H(\mathbb{D})$ and $z,w\in\mathbb{D}$ with $\beta(z,w)<r$.
\end{lemma}

\begin{lemma}\label{lemma2.2}
Let $\alpha>-1$, $0<p<\infty$ and $r_1>2r>0$ satisfying
\begin{equation}\label{equa2.5}
\frac{2}{\tanh(r_1/2)}\cdot \frac{\tanh(r)}{1-\tanh(r)}<\frac{1}{2}.
\end{equation}
Suppose $a_1, a_2, a_3\in\mathbb{C}\backslash\{0\}$ with $a_1+a_2+a_3=0$. There exists a constant $C=C(\alpha,p,r,r_1)>0$ such that
\begin{align*}
&\quad \big|a_1f(z_1)+a_2f(z_2)+a_3f(z_3)\big|^p\\
&\leq C\left(\frac{|a_1z_1+a_2z_2+a_3z_3|^p}{(1-|z_1|^2)^p}+\Big[|a_2|^{p}\rho^{2p}(z_1,z_2)+|a_3|^{p}\rho^{2p}(z_1,z_3)\Big]\right)\frac{\int_{D(z,r_1)}|f(w)|^p{\rm d}A_{\alpha}(w)}{(1-|z_1|^2)^{2+\alpha}}
\end{align*}
for all $f\in H(\mathbb{D})$ and $z_1, z_2, z_3\in \mathbb{D}$ with $\beta(z_1, z_2)<r$ and $\beta(z_1, z_3)<r$.
\end{lemma}

\begin{proof}
For simplicity, set $s=\tanh(r)$ and $s_1=\tanh(r_1/2)$. Consider the Taylor expansions of $f(z_2)$ and $f(z_3)$ at $z_1$: 
\[
    f(z_2)=\sum_{j=0}^{\infty}\frac{f^{(j)}(z_1)}{j!}(z_2-z_1)^j,\quad f(z_3)=\sum_{j=0}^{\infty}\frac{f^{(j)}(z_1)}{j!}(z_3-z_1)^j.
\]
Since $a_1+a_2+a_3 = 0$, by the triangle inequality, we get
\begin{equation*}
\begin{split}
&\quad |a_1f(z_1)+a_2f(z_2)+a_3f(z_3)|^p\\
&\lesssim \left|f'(z_1)\right|^p|a_1z_1+a_2z_2+a_3z_3|^p+\left|\sum_{j=2}^{\infty}\frac{f^{(j)}(z_1)}{j!}\Big[a_2(z_2-z_1)^j+a_3(z_3-z_1)^j\Big]\right|^p.
\end{split}
\end{equation*}
On the one hand, it follows from \eqref{equa2.4} that
\begin{equation}\label{equa2.6}
|f'(z_1)|^p|a_1z_1+a_2z_2+a_3z_3|^p\lesssim \frac{|a_1z_1+a_2z_2+a_3z_3|^p}{(1-|z_1|^2)^{2+\alpha+p}}\int_{D(z_1,r_1)}|f(w)|^p{\rm d}A_{\alpha}(w).
\end{equation}
On the other hand, by \eqref{equa2.4} again, we get
\begin{align*}
&\quad \left|\sum_{j=2}^{\infty}\frac{f^{(j)}(z_1)}{j!}\Big[a_2(z_2-z_1)^j+a_3(z_3-z_1)^j\Big]\right|^p\\
&\lesssim \frac{\int_{D(z_1,r_1)}|f(w)|^p{\rm d}A_{\alpha}(w)}{(1-|z_1|^2)^{2+\alpha}}\Bigg(\sum_{j=2}^{\infty}\Big(\frac{2}{s_1}\Big)^j\frac{\left|a_2(z_2-z_1)^j+a_3(z_3-z_1)^j\right|}{(1-|z_1|^2)^{j}}\Bigg)^p.
\end{align*}
Using \eqref{equa2.2}, we have
\begin{equation*}
\frac{|z_2-z_1|}{1-|z_1|^2}\leq \frac{\rho(z_1,z_2)}{1-s}\quad \text{and}\quad \frac{|z_3-z_1|}{1-|z_1|^2}\leq \frac{\rho(z_1,z_3)}{1-s}.
\end{equation*}
It follows that
\begin{equation}\label{equa2.7}
\begin{split}
&\quad \left|\sum_{j=2}^{\infty}\frac{f^{(j)}(z_1)}{j!}\Big[a_2(z_2-z_1)^j+a_3(z_3-z_1)^j\Big]\right|^p\\
&\lesssim \frac{\int_{D(z_1,r_1)}|f(w)|^p{\rm d}A_{\alpha}(w)}{(1-|z_1|^2)^{2+\alpha}}\Big[|a_2|^p\rho^{2p}(z_1,z_2)+|a_3|^p\rho^{2p}(z_1,z_3)\Big]\Bigg(\sum_{j=2}^{\infty}\Big(\frac{2}{s_1}\Big)^j\Big(\frac{s}{1-s}\Big)^{j-2}\Bigg)^p\\
&\lesssim \Big[|a_2|^p\rho^{2p}(z_1,z_2)+|a_3|^p\rho^{2p}(z_1,z_3)\Big]\frac{\int_{D(z_1.r_1)}|f(w)|^p{\rm d}A_{\alpha}(w)}{(1-|z_1|^2)^{2+\alpha}},
\end{split}
\end{equation}
since $\sum_{j=2}^{\infty}\big(\frac{2}{s_1}\big)^j\big(\frac{s}{1-s}\big)^{j-2}$ is convergent by assumption. Combining \eqref{equa2.6} and \eqref{equa2.7}, the proof is complete.
\end{proof}

Given $r>0$, an $r$-lattice in the Bergman metric is a sequence $\{\lambda_j\}$ in $\mathbb{D}$ such that $\bigcup_{j=1}^{\infty}D(\lambda_j,r)=\mathbb{D}$ and the sets $D(\lambda_j,r/2)$ are pairwise disjoint. The existence of $r$-lattice in the Bergman metric is ensured by \cite[Lemma 4.8]{Zk}. And according to \cite[Lemma 4.7]{Zk}, if $\{\lambda_j\}$ is an $r$-lattice, then there exists $N_0\in\mathbb{N}$ such that every point in $\mathbb{D}$ belongs to at most $N_0$ of the sets $D(\lambda_j,4r)$.

\begin{lemma}\label{lemma2.3}
Suppose $r>0$ and $\{\lambda_j\}$ is an $r$-lattice in the Bergman metric. There exists a finite partition $\{\lambda_j\}=\bigcup_{l=1}^{m}\Lambda_l$ such that for each $l$, the disks $\{D(\lambda_j,2r): \lambda_j\in \Lambda_l\}$ are pairwise disjoint.
\end{lemma}

\begin{proof}
Define a graph on the lattice by joining $\lambda_i$ and $\lambda_j$ whenever $D(\lambda_i,2r)\cap D(\lambda_j,2r)\neq \emptyset$. Since every point in $\mathbb{D}$ belongs to at most $N_0$ of the sets $D(\lambda_j,2r)$, the degree of every vertex is uniformly bounded. Any graph with bounded degree is finitely colorable, and each color class yields the desired pairwise disjointness.
\end{proof}

\subsection{Test functions}

From \eqref{equa2.4}, it is known that the linear point evaluation of $n$th order $f\mapsto f^{(n)}(z)$, is bounded on $A_{\alpha}^p(\mathbb{D})$ for each $z\in\mathbb{D}$. In particular, when $p=2$, by the Riesz representation theorem in Hilbert space theory, there exists a unique function $K_{z,\alpha}^{[n]}\in A_{\alpha}^2(\mathbb{D})$ such that
\[
    f^{(n)}(z)=\langle f, K_{z,\alpha}^{[n]}\rangle,\quad \forall f\in A_{\alpha}^2(\mathbb{D}).
\]
$K_{z,\alpha}^{[n]}$ is called the reproducing kernel function in $A_{\alpha}^2(\mathbb{D})$ of order $n$, whose explicit formula is known as 
\[
    K_{z,\alpha}^{[0]}(w)=\frac{1}{(1-\overline{z}w)^{2+\alpha}},\quad w\in\mathbb{D},
\]
and $K_{z,\alpha}^{[n]}=\frac{\partial^nK_{z,\alpha}^{[0]}}{\partial\overline{z}^n}(w)$. 
%A straightforward computation gives that
%\begin{equation}\label{equa2.8}
%\left\|K_z^{[n]}\right\|_2^2=(K_z^{[n]})^{(n)}(z)\simeq \frac{1}{(1-|z|^2)^{2+\alpha+2n}}.
%\end{equation}

For simplicity, for any $z\in\mathbb{D}$ and $k,N\in\mathbb{N}$, let
\begin{equation*}
F_{z,N}^{[k]}(w)=\frac{w^k}{(1-\overline{z}w)^{N+k}},\quad w\in\mathbb{D},
\end{equation*}
and $f_{z,N,p}^{[k]}=(1-|z|^2)^{N+k-\frac{2+\alpha}{p}}F_{z,N}^{[k]}$. When $N>\max\{1,\frac{2+\alpha}{p}\}$, according to Lemma 3.10 and Lemma 4.26 in \cite{Zk}, $\|f_{z,N,p}^{[k]}\|\simeq 1$. Besides, $f_{z,N,p}^{[k]}$ converges to 0 uniformly on compact subsets $D$ as $|z|\to 1^-$.

The following lemma is contained in \cite[Theorem 4.33]{Zk}.

\begin{lemma}\label{lemma2.4}
Let $\{\lambda_j\}$ be an $r$-lattice in the Bergman metric. Suppose $\alpha>-1$, $0<p<\infty$ and $N,i$ be non-negative integers with $N>\max\{1,\frac{1}{p}\}+\frac{1+\alpha}{p}$. For any $\mathbf{c}=\{c_j\}\in l^p$, let
\[
    H_{\mathbf{c},N,p}^{[i]}(z)=\sum_{j}c_jf_{\lambda_j,N,p}^{[i]},\quad z\in\mathbb{D}.
\]
Then $H_{\mathbf{c},N,p}^{[i]}\in A_{\alpha}^p(\mathbb{D})$ and $\|H_{\mathbf{c},N,p}^{[i]}\|_p\lesssim \|\{c_j\}\|_{l^p}$.
\end{lemma}

\subsection{Compactness and Schatten class membership}

Suppose $X$ and $Y$ are two complete metrizable topological vector spaces, a bounded linear operator $T: X\to Y$ is said to be compact if the image of each bounded sequence in $X$ has convergent subsequence in $Y$. The following compactness criterion derives from \cite[Proposition 3.11]{CcMb}, see also \cite[Lemma 2.1]{CbCkKhYj}.

\begin{lemma}\label{lemma2.5}
Let $\alpha>-1$ and $0<p,q<\infty$. Let $T$ be a linear combinations of composition operators and assume $T: A_{\alpha}^p(\mathbb{D})\to A_{\alpha}^q(\mathbb{D})$ is bounded. Then $T: A_{\alpha}^p(\mathbb{D})\to A_{\alpha}^q(\mathbb{D})$ is compact if and only if $\|Tf_j\|_q\to 0$ for any bounded sequence $\{f_j\}$ in $A_{\alpha}^p(\mathbb{D})$ that converges to 0 uniformly on compact subsets of $\mathbb{D}$.
\end{lemma}

The next Lemma provides an estimate for operators in the Schatten class $\mathcal{S}_p$.

\begin{lemma}\label{lemma2.6}
Let $H, K$ be two Hilbert spaces, $1\leq p<\infty$, and $T\in \mathcal{S}_p(H,K)$. Suppose the sequence $\{h_j\}\subset H$ is Bessel with bound $B$, and $\{P_j\}$ is a family of pairwise orthogonal projections on $K$. Then
\begin{equation}\label{equa2.09}
\sum_{j}\left\|P_j Th_j\right\|_K^p\leq B^{p/2}\|T\|_{\mathcal{S}_p}^p.
\end{equation}
\end{lemma}

\begin{proof}
Define an operator $J: l^2\to H$ by $Je_j=h_j$, where $\{e_j\}$ denotes the standard orthonormal basis of $l^2$. The Bessel condition implies $\|J\|\leq B^{1/2}$. For a finite index set $F\in\mathbb{N}$, let $Q_j=e_j\otimes e_j$ and $Q_F=\sum_{j\in F}Q_j$. Define $D_F: l^2\to K$ by 
\[
    D_F=\sum_{j\in F}P_jTJQ_j.
\]
For independent Rademacher variables $\varepsilon_j\in \{\pm 1\}$, define operators
\[
    U_{\varepsilon}=\big(I_K-P_F\big)+\sum_{j\in F}\varepsilon_j P_j\quad \text{and}\quad V_{\varepsilon}=\big(I_{l^2}-Q_F\big)+\sum_{j\in F}\varepsilon_j Q_j,
\]
where $P_F=\sum_{j\in F}P_j$. Then both $U_{\varepsilon}$ and $V_{\varepsilon}$ are self-adjoint unitaries. A direct expansion gives 
\begin{equation*}
D_F=\mathbb{E}_{\varepsilon}\left[U_{\varepsilon}TJQ_FV_{\varepsilon}\right].
\end{equation*}
Since $\mathcal{S}_p$ is a normed operator ideal for $p\geq 1$, we obtain
\begin{equation*}
\begin{split}
\|D_F\|_{\mathcal{S}_p}&\leq \mathbb{E}_{\varepsilon}\left(\|U_{\varepsilon}TJQ_FV_{\varepsilon}\|_{\mathcal{S}_p}\right)=\mathbb{E}_{\varepsilon}\left(\|TJQ_F\|_{\mathcal{S}_p}\right)=\|TJQ_F\|_{\mathcal{S}_p}\\
&\leq \|T\|_{\mathcal{S}_p}\|JQ_F\|\leq B^{1/2}\|T\|_{\mathcal{S}_p}.
\end{split}
\end{equation*}
On the other hand, for $j\in F$, $D_Fe_j=P_jTh_j$, and these vectors are pairwise orthogonal. Hence,
\[
    D_F^*D_F\,e_j=\|P_jTh_j\|_K^2\,e_j.
\]
It follows that
\[
    \sum_{j\in F}\|P_jTh_j\|_K^p=\|D_F\|_{\mathcal{S}_p}^p\leq B^{p/2}\|T\|_{\mathcal{S}_p}^p.
\]
Taking the supremum over all finite $F$ yields the desired inequality \eqref{equa2.09}.
\end{proof}

\subsection{Carleson measure}

Geometric characterization of $(p,q)$-Carleson measures have been established for some time. We recall the following lemma from \cite{Ld1}.

\begin{lemma}\label{lemma2.7}
Let $\mu$ be a positive Borel measure on $\mathbb{D}$ and $0<p,q<\infty$.
\begin{itemize}
\item[(i)] If $0<p\leq q<\infty$, then $\mu$ is a $(p,q)$-Carleson measure on $\mathbb{D}$ if and only if
\[
    \sup_{z\in\mathbb{D}}\mathcal{M}_{r,\frac{q}{p}}(\mu)(z)<\infty
\]
for some (or any) $r>0$. And $\mu$ is a vanishing $(p,q)$-Carleson measure if and only if 
\[
    \lim\limits_{|z|\to 1^-}\mathcal{M}_{r,\frac{q}{p}}(\mu)(z)=0
\]
for some (or any) $r>0$.
\item[(ii)] If $0<q<p<\infty$, then $\mu$ is a $(p,q)$-Carleson measure if and only if it is vanishing $(p,q)$-Carleson, and if and only if
\[
    \mathcal{M}_{r}(\mu)\in L^{\frac{p}{p-q}}(\mathbb{D},{\rm d}A_{\alpha})
\]
for some (or any) $r>0$.
\end{itemize}
\end{lemma}

Given a positive Borel measure $\mu$ on $\mathbb{D}$, the Toeplitz operator $T_{\mu}$ acting on $A_{\alpha}^2$ is the densely defined integral operator
\[
    T_{\mu}f(z)=\int_{\mathbb{D}}\frac{f(w)}{(1-z\overline{w})^{2+\alpha}}{\rm d}\mu(w),\quad z\in\mathbb{D}.
\]
The following Lemma derives from \cite{HxYz}.

\begin{lemma}\label{lemma2.8}
Suppose $\mu$ is a vanishing Carleson measure and $R>r>0$. Let ${\rm d}\mu=\mathcal{M}_r(\mu){\rm d}A_{\alpha}$. If $\mathcal{M}_R(\mu)\in L^p(\mathbb{D},{\rm d}\lambda)$, then $T_{\nu}\in \mathcal{S}_p(A_{\alpha}^2)$.
\end{lemma}

\section{Necessary conditions}

To prove the main results, in this section, we first present some necessary conditions. Before that, we recall some basic facts about Khinchine's inequality. 
%An introduction to this topic can be found in Appendix of [XXX].

Let $\{r_j(t)\}$ denote the sequence of Rademacher functions defined by 
\[
    r_0(t)=\left\{
    \begin{aligned}
    &1,& \text{if}\,\, 0\leq t-[t]<\frac{1}{2},\\
    &-1, & \text{if}\,\, \frac{1}{2}\leq t-[t]<1,
    \end{aligned}
    \right.
\]
where $[t]$ denotes the largest integer not greater than $t$ and $r_j(t)=r_0(2^jt)$ for $j\geq 1$. If $0<p<\infty$, the Khinchine's inequality states that
\begin{equation*}
\Bigg(\sum_{j}|c_j|^2\Bigg)^{p/2}\simeq \int_{0}^1\Bigg|\sum_{j}c_jr_j(t)\Bigg|^p{\rm d}t
\end{equation*}
for any complex sequence $\{c_j\}$.

\begin{theorem}\label{theorem3.1}
Let $\alpha>-1$, $0<p,q<\infty$ and $a_1, a_2, a_3\in\mathbb{C}\backslash\{0\}$. Suppose $\varphi_1, \varphi_2,\varphi_3\in S(\mathbb{D})$. If $a_1C_{\varphi_1}+a_2C_{\varphi_2}+a_3C_{\varphi_3}: A_{\alpha}^p(\mathbb{D})\to A_{\alpha}^q(\mathbb{D})$ is bounded (compact, resp.), then each $\omega_{\varphi_i,q}$, $i=1,2,3$, is a (vanishing, resp.) $(p,q)$-Carleson measure. Moreover, if $a_1+a_2\neq 0$, then $(\rho_{1,3}^{2q}{\rm d}A_{\alpha})\circ\varphi_1^{-1}$ and $(\rho_{2,3}^{2q}{\rm d}A_{\alpha})\circ\varphi_2^{-1}$ are also (vanishing, resp.) $(p,q)$-Carleson measures.
\end{theorem}

\begin{proof}
We first consider the case $p\leq q$. Assume $a_1C_{\varphi_1}+a_2C_{\varphi_2}+a_3C_{\varphi_3}$ is bounded from $A_{\alpha}^p(\mathbb{D})$ to $A_{\alpha}^q(\mathbb{D})$. We use the test functions $f_{z,N,p}^{[k]}$ to get
\begin{equation}\label{equa3.1}
L_k:=\sup_{z\in\mathbb{D}}\left\|(a_1C_{\varphi_1}+a_2C_{\varphi_2}+a_3C_{\varphi_3})f_{z,N,p}^{[k]}\right\|_{q}^q<\infty,\quad k\in\mathbb{N}.
\end{equation}
For simplicity, set
\[
    Q_{z}^{i,j}(w)=\frac{1-\overline{z}\varphi_i(w)}{1-\overline{z}\varphi_j(w)},\quad w\in\mathbb{D},\,\, i,j=1,2,3.
\]
Fix $r>0$, denote by $D_{\varphi_i}(z,r)=\varphi_i^{-1}(D(z,r))$. Taking $k=0$ in \eqref{equa3.1}, we use \eqref{equa2.2} to obtain
\begin{equation}\label{equa3.2}
\begin{split}
L_0&=\sup_{z\in\mathbb{D}}\int_{\mathbb{D}}\left|(a_1C_{\varphi_1}+a_2C_{\varphi_2}+a_3C_{\varphi_3})f_{z,N,p}^{[0]}(w)\right|^q{\rm d}A_{\alpha}(w)\\
&\gtrsim \sup_{z\in\mathbb{D}}\frac{\int_{D_{\varphi_1}(z,r)}\left|a_1+a_2\big[Q_z^{1,2}(w)\big]^N+a_3\big[Q_z^{1,3}(w)\big]^N\right|^q{\rm d}A_{\alpha}(w)}{(1-|z|^2)^{q(2+\alpha)/p}}.
\end{split}
\end{equation}
Similarly, taking $k=1$ and $k=2$ in \eqref{equa3.1}, respectively, we get
\begin{equation}\label{equa3.3}
\sup_{z\in\mathbb{D}}\frac{\int_{D_{\varphi_1}(z,r)}\left|a_1\varphi_1(w)+a_2\varphi_2(w)\big[Q_z^{1,2}(w)\big]^{N+1}+a_3\varphi_3(w)\big[Q_z^{1,3}(w)\big]^{N+1}\right|^q{\rm d}A_{\alpha}(w)}{(1-|z|^2)^{q(2+\alpha)/p}}\lesssim L_1,
\end{equation}
and 
\begin{equation}\label{equa3.4}
\sup_{z\in\mathbb{D}}\frac{\int_{D_{\varphi_1}(z,r)}\left|a_1\varphi_1^2(w)+a_2\varphi_2^2(w)\big[Q_z^{1,2}(w)\big]^{N+2}+a_3\varphi_3^2(w)\big[Q_z^{1,3}(w)\big]^{N+2}\right|^q{\rm d}A_{\alpha}(w)}{(1-|z|^2)^{q(2+\alpha)/p}}\lesssim L_2.
\end{equation}
Note that $\big|Q_z^{1,3}(w)\big|\lesssim 1$ when $w\in D_{\varphi_1}(z,r)$ by \eqref{equa2.2}. So multiplying the integrand in \eqref{equa3.2} by $|\varphi_3(w)|^q\big|Q_{z}^{1,3}(w)\big|^q$, adding the result to \eqref{equa3.3}, and applying the triangle inequality, we obtain
\begin{equation}\label{equa3.5}
\begin{split}
&\quad\sup_{z\in\mathbb{D}}\frac{\int_{D_{\varphi_1}(z,r)}\left|a_1\big(\varphi_1-\varphi_3Q_{z}^{1,3}\big)+a_2\big(\varphi_2Q_{z}^{1,2}-\varphi_3Q_{z}^{1,3}\big)\cdot(Q_z^{1,2})^N\right|^q{\rm d}A_{\alpha}}{(1-|z|^2)^{q(2+\alpha)/p}}\\
&=\sup_{z\in\mathbb{D}}\frac{\int_{D_{\varphi_1}(z,r)}\left|a_1\frac{\varphi_1-\varphi_3}{1-\overline{z}\varphi_3}+a_2\frac{\varphi_2-\varphi_3}{1-\overline{z}\varphi_3}\cdot(Q_z^{1,2})^{N+1}\right|^q{\rm d}A_{\alpha}}{(1-|z|^2)^{q(2+\alpha)/p}}\lesssim L_0+L_1.
\end{split}
\end{equation}
Similarly, multiplying the integrand in \eqref{equa3.3} by $|\varphi_3(w)|^q|Q_z^{1,3}(w)|^q$, and adding the result to \eqref{equa3.4}, the triangle inequality gives that
\begin{equation}\label{equa3.6}
\sup_{z\in\mathbb{D}}\frac{\int_{D_{\varphi_1}(z,r)}\left|a_1\varphi_1(w)\frac{\varphi_1(w)-\varphi_3(w)}{1-\overline{z}\varphi_3(w)}+a_2\varphi_2(w)\frac{\varphi_2(w)-\varphi_3(w)}{1-\overline{z}\varphi_3(w)}(Q_z^{1,2}(w))^{N+2}\right|^q{\rm d}A_{\alpha}(w)}{(1-|z|^2)^{q(2+\alpha)/p}}\lesssim L_1+L_2.
\end{equation}
Note also that $\big|Q_z^{1,2}(w)\big|\lesssim 1$ when $w\in D_{\varphi_1}(z,r)$. So multiplying the integrand  in \eqref{equa3.5} by $|\varphi_2(w)|^q\big|Q_{z}^{1,2}(w)\big|^q$, and adding the result to \eqref{equa3.6}, by the triangle inequality, we get
\begin{equation}\label{equa3.7}
\begin{split}
&\quad \sup_{z\in\mathbb{D}}\frac{\int_{D_{\varphi_1}(z,r)}\left|a_1\big[\varphi_1(w)-\varphi_2(w)Q_z^{1,2}(w)\big]\cdot \frac{\varphi_1(w)-\varphi_3(w)}{1-\overline{z}\varphi_3(w)}\right|^q{\rm d}A_{\alpha}(w)}{(1-|z|^2)^{q(2+\alpha)/p}}\\
&=\sup_{z\in\mathbb{D}}\frac{\int_{D_{\varphi_1}(z,r)}\left|a_1\frac{\varphi_1(w)-\varphi_2(w)}{1-\overline{z}\varphi_2(w)}\cdot \frac{\varphi_1(w)-\varphi_3(w)}{1-\overline{z}\varphi_3(w)}\right|^q{\rm d}A_{\alpha}(w)}{(1-|z|^2)^{q(2+\alpha)/p}}\lesssim L_0+L_1+L_2.
\end{split}
\end{equation}
When $w\in D_{\varphi_1}(z,r)$, by \eqref{equa2.3}, we know that $|1-\overline{z}\varphi_2(w)|\simeq |1-\overline{\varphi_1(w)}\varphi_2(w)|$ and $|1-\overline{z}\varphi_3(w)|\simeq |1-\overline{\varphi_1(w)}\varphi_3(w)|$. Then it follows from \eqref{equa3.7} that
\begin{equation}\label{equa3.8}
\sup_{z\in\mathbb{D}}\frac{\int_{D_{\varphi_1}(z,r)}\rho_{1,2}^q(w)\cdot \rho_{1,3}^q(w){\rm d}A_{\alpha}(w)}{(1-|z|^2)^{q(2+\alpha)/p}}\lesssim L_0+L_1+L_2<\infty.
\end{equation}
This means that $\omega_{\varphi_1,q}$ is a $(p,q)$-Carleson measure by Lemma \ref{lemma2.7}. Similarly, $\omega_{\varphi_2,q}$ and $\omega_{\varphi_3,q}$ are also $(p,q)$-Carleson measures.

On the other hand, 
\begin{equation}\label{equa3.9}
\begin{split}
&\quad a_1\frac{\varphi_1(w)-\varphi_3(w)}{1-\overline{z}\varphi_3(w)}+a_2\frac{\varphi_2(w)-\varphi_3(w)}{1-\overline{z}\varphi_3(w)}\big[Q_z^{1,2}(w)\big]^{N+1}\\
&=(a_1+a_2)\frac{\varphi_1(w)-\varphi_3(w)}{1-\overline{z}\varphi_3(w)}-a_2\frac{\varphi_1(w)-\varphi_3(w)}{1-\overline{z}\varphi_3(w)}\left[1-\left(Q_z^{1,2}(w)\right)^{N+1}\right]\\
&\qquad\qquad\qquad\qquad\quad\quad+a_2\frac{\varphi_2(w)-\varphi_1(w)}{1-\overline{z}\varphi_3(w)}\big[Q_z^{1,2}(w)\big]^{N+1}.
\end{split}
\end{equation}
By \eqref{equa2.2} and \eqref{equa2.3}, when $w\in D_{\varphi_1}(z,r)$, we have $\left|\frac{\varphi_1(w)-\varphi_3(w)}{1-\overline{z}\varphi_3(w)}\right|\simeq \rho_{1,3}(w)$,
\begin{equation}\label{equa3.10}
\left|\frac{\varphi_1(w)-\varphi_3(w)}{1-\overline{z}\varphi_3(w)}\right|\cdot \left|1-\big[Q_{z}^{1,2}(w)\big]^{N+1}\right|\lesssim \rho_{1,3}(w)\cdot \rho_{1,2}(w),
\end{equation}
and 
\begin{equation*}
\left|\frac{\varphi_2(w)-\varphi_1(w)}{1-\overline{z}\varphi_3(w)}\right|\big|Q_z^{1,2}(w)\big|^{N+1}=\left|\frac{\varphi_2(w)-\varphi_1(w)}{1-\overline{z}\varphi_2(w)}\right|\big|Q_z^{1,3}(w)\big|\cdot\big|Q_{z}^{1,2}(w)\big|^N\lesssim \rho_{1,2}(w).
\end{equation*}
Consequently, if $a_1+a_2\neq 0$, then combining \eqref{equa3.5} and \eqref{equa3.8}, we obtain
\begin{equation}\label{equa3.011}
    \sup_{z\in\mathbb{D}}\frac{\int_{D_{\varphi_1}(z,r)}\rho_{1,3}^{2q}(w){\rm d}A_{\alpha}(w)}{(1-|z|^2)^{q(2+\alpha)/p}}\lesssim L_0+L_1+L_2<\infty.
\end{equation}
This means that $(\rho_{1,3}^{2q}{\rm d}A_{\alpha})\circ\varphi_1^{-1}$ is a $(p,q)$-Carleson measure by Lemma \ref{lemma2.7}. Similarly, $(\rho_{2,3}^{2q}{\rm d}A_{\alpha})\circ\varphi_2^{-1}$ is also a $(p,q)$-Carleson measures.

Now we assume $a_1C_{\varphi_1}+a_2C_{\varphi_2}+a_3C_{\varphi_3}: A_{\alpha}^p(\mathbb{D})\to A_{\alpha}^q{\mathbb(D)}$ is compact. By Lemma \ref{lemma2.5}, we have
\begin{equation*}
\lim\limits_{|z|\to 1^-}\left\|(a_1C_{\varphi_1}+a_2C_{\varphi_2}+a_3C_{\varphi_3})f_{z,N,p}^{[k]}\right\|_q=0,\quad k\in\mathbb{N}.
\end{equation*}
Then modifying the proof of the boundedness part, one only needs to replace ``$\sup\limits_{z\in\mathbb{D}}$'' by ``$\lim\limits_{|z|\to 1^-}$'' and replace ``$<\infty$'' by ``$=0$'' respectively, in the corresponding argument. We omit the routine details.

Next we turn to the proof for the case $p>q$. In this case, by Lemma \ref{lemma2.7}, being $(p,q)$-Carleson is equivalent to being vanishing $(p,q)$-Carleson for a positive measure $\mu$. So we only need to show that the measure $\omega_{\varphi_i,q}(i=1,2,3)$, $(\rho_{1,3}^{2q}{\rm d}A_{\alpha})\circ\varphi_1^{-1}$ and $(\rho_{2,3}^{2q}{\rm d}A_{\alpha})\circ\varphi_2^{-1}$ are $(p,q)$-Carleson measures if $a_1C_{\varphi_1}+a_2C_{\varphi_2}+a_3C_{\varphi_3}: A_{\alpha}^p(\mathbb{D})\to A_{\alpha}^q(\mathbb{D})$ is bounded, provided $a_1+a_2\neq 0$.

To this end, fix $r>0$ and let $\{\lambda_j\}$ be an $r$-lattice in the Bergman metric and $\mathbf{c}=\{c_j\}\in l^p$. Applying the test functions $H_{\mathbf{c},N,p}^{[i]}$ in Lemma \ref{lemma2.4} to obtain
\begin{equation}\label{equa3.11}
\left\|(a_1C_{\varphi_1}+a_2C_{\varphi_2}+a_3C_{\varphi_3})H_{\mathbf{c},N,p}^{[i]}\right\|_q\lesssim \|\{c_j\}\|_{l^p},\quad i=0, 1, 2,
\end{equation}
for $N>\max\{1,\frac{1}{p}\}+\frac{\alpha+1}{p}$. Taking $i=0$ in \eqref{equa3.11}, we get
\begin{equation*}
\int_{\mathbb{D}}\left|\sum_{j=1}^{\infty}c_j\frac{a_1+a_2(Q_{\lambda_j}^{1,2})^N+a_3(Q_{\lambda_j}^{1,3})^N}{(1-|\lambda_j|^2)^{(2+\alpha)/p}}\Bigg(\frac{1-|\lambda_j|^2}{1-\overline{\lambda}_j\varphi_1}\Bigg)^N\right|^q{\rm d}A_{\alpha}\lesssim \|\{c_j\}\|_{l^p}^q.
\end{equation*}
Replacing $c_j$ by $r_j(t)c_j$ in the above inequality and integrating both sides with respect to $t$ over the interval $[0,1]$, we obtain
\begin{equation*}
\int_{0}^1\int_{\mathbb{D}}\left|\sum_{j=1}^{\infty}c_jr_j(t)\frac{a_1+a_2\big[Q_{\lambda_j}^{1,2}(z)\big]^N+a_3\big[Q_{\lambda_j}^{1,3}(z)\big]^N}{(1-|\lambda_j|^2)^{(2+\alpha)/p}}\Bigg(\frac{1-|\lambda_j|^2}{1-\overline{\lambda}_j\varphi_1(z)}\Bigg)^N\right|^q{\rm d}A_{\alpha}(z)\,{\rm d}t\lesssim \|\{c_j\}\|_{l^p}^q.
\end{equation*}
This, along with Khinchine's inequality and Fubini's Theorem, implies that
\begin{equation}\label{equa3.12}
\begin{split}
&\quad \int_{\mathbb{D}}\left(\sum_{j=1}^{\infty}|c_j|^2\frac{\big|a_1+a_2\big[Q_{\lambda_j}^{1,2}(z)\big]^N+a_3\big[Q_{\lambda_j}^{1,3}(z)\big]^N\big|^2}{(1-|\lambda_j|^2)^{2(2+\alpha)/p}}\Bigg(\frac{1-|\lambda_j|^2}{|1-\overline{\lambda}_j\varphi_1(z)|}\Bigg)^{2N}\right)^{\frac{q}{2}}{\rm d}A_{\alpha}(z)\\
&\lesssim \int_{\mathbb{D}}\int_{0}^1\left|\sum_{j=1}^{\infty}c_jr_j(t)\frac{a_1+a_2\big[Q_{\lambda_j}^{1,2}(z)\big]^N+a_3\big[Q_{\lambda_j}^{1,3}(z)\big]^N}{(1-|\lambda_j|^2)^{(2+\alpha)/p}}\Bigg(\frac{1-|\lambda_j|^2}{1-\overline{\lambda}_j\varphi_1(z)}\Bigg)^N\right|^q{\rm d}t\,{\rm d}A_{\alpha}(z)\\
&\lesssim \int_{0}^1\int_{\mathbb{D}}\left|\sum_{j=1}^{\infty}c_jr_j(t)\frac{a_1+a_2\big[Q_{\lambda_j}^{1,2}(z)\big]^N+a_3\big[Q_{\lambda_j}^{1,3}(z)\big]^N}{(1-|\lambda_j|^2)^{(2+\alpha)/p}}\Bigg(\frac{1-|\lambda_j|^2}{1-\overline{\lambda}_j\varphi_1(z)}\Bigg)^N\right|^q{\rm d}A_{\alpha}(z)\,{\rm d}t\\
&\lesssim \|\{c_j\}\|_{l^p}^q.
\end{split}
\end{equation}
Let $\chi_j$ be the characteristic function of the set $D_{\varphi_1}(\lambda_j,2r)$. From \eqref{equa2.2}, we know that
\begin{equation*}
\chi_j(z)\lesssim \frac{1-|\lambda_j|^2}{|1-\overline{\lambda}_j\varphi_1(z)|}.
\end{equation*}
So by \eqref{equa3.12}, we get
\begin{equation*}
\int_{\mathbb{D}}\left(\sum_{j=1}^{\infty}|c_j|^2\chi_j(z)\frac{\big|a_1+a_2\big[Q_{\lambda_j}^{1,2}(z)\big]^N+a_3\big[Q_{\lambda_j}^{1,3}(z)\big]^N\big|^2}{(1-|\lambda_j|^2)^{2(\alpha+2)/p}}\right)^{\frac{q}{2}}{\rm d}A_{\alpha}(z)\lesssim \|\{c_j\}\|_{l^p}^q.
\end{equation*}
Recall that there exists a positive integer $N_0$ such that every point in $\mathbb{D}$ belongs to at most $N_0$ of the sets $D(\lambda_j,2r)$. Applying Minkowski's inequality if $q\geq 2$ and H${\rm \ddot{o}}$lder's inequality if $q<2$, we obtain
\begin{equation*}
\begin{split}
&\quad \sum_{j=1}^{\infty}|c_j|^q\frac{\int_{D_{\varphi_1}(\lambda_j,2r)}\big|a_1+a_2\big[Q_{\lambda_j}^{1,2}(z)\big]^N+a_3\big[Q_{\lambda_j}^{1,3}(z)\big]^N\big|^q\,{\rm d}A_{\alpha}(z)}{(1-|\lambda_j|^2)^{q(2+\alpha)/p}}\\
&\leq C\int_{\mathbb{D}}\left(\sum_{j=1}^{\infty}|c_j|^2\chi_j(z)\frac{\big|a_1+a_2\big[Q_{\lambda_j}^{1,2}(z)\big]^N+a_3\big[Q_{\lambda_j}^{1,3}(z)\big]^N\big|^2}{(1-|\lambda_j|^2)^{2(\alpha+2)/p}}\right)^{\frac{q}{2}}{\rm d}A_{\alpha}(z)\lesssim \|\{c_j\}\|_{l^p}^q,
\end{split}
\end{equation*}
where $C=\max\{N_0^{1-\frac{q}{2}},1\}$. This means that the sequence 
\begin{equation*}
\left\{\frac{\int_{D_{\varphi_1}(\lambda_j,2r)}\big|a_1+a_2\big[Q_{\lambda_j}^{1,2}(z)\big]^N+a_3\big[Q_{\lambda_j}^{1,3}(z)\big]^N\big|^q{\rm d}A_{\alpha}(z)}{(1-|\lambda_j|^2)^{q(2+\alpha)/p}}\right\}_{j=1}^{\infty}
\end{equation*}
belongs to the dual of $l^{\frac{p}{q}}$, or equivalently,
\begin{equation}\label{equa3.13}
\sum_{j=1}^{\infty}\left(\frac{\int_{D_{\varphi_1}(\lambda_j,2r)}\big|a_1+a_2\big[Q_{\lambda_j}^{1,2}(z)\big]^N+a_3\big[Q_{\lambda_j}^{1,3}(z)\big]^N\big|^q{\rm d}A_{\alpha}(z)}{(1-|\lambda_j|^2)^{q(2+\alpha)/p}}\right)^{\frac{p}{p-q}}<\infty.
\end{equation}
Through similar arguments as above, taking $i=1$ and $i=2$, respectively, in \eqref{equa3.11}, we get
\begin{equation}\label{equa3.14}
\sum_{j=1}^{\infty}\left(\frac{\int_{D_{\varphi_1}(\lambda_j,2r)}\big|a_1\varphi_1(z)+a_2\varphi_2(z)\big[Q_{\lambda_j}^{1,2}(z)\big]^{N+1}+a_3\varphi_3(z)\big[Q_{\lambda_j}^{1,3}(z)\big]^{N+1}\big|^q{\rm d}A_{\alpha}(z)}{(1-|\lambda_j|^2)^{q(2+\alpha)/p}}\right)^{\frac{p}{p-q}}<\infty,
\end{equation}
and 
\begin{equation}\label{equa3.15}
\sum_{j=1}^{\infty}\left(\frac{\int_{D_{\varphi_1}(\lambda_j,2r)}\big|a_1\varphi_1^2(z)+a_2\varphi_2^2(z)\big[Q_{\lambda_j}^{1,2}(z)\big]^{N+2}+a_3\varphi_3^2(z)\big[Q_{\lambda_j}^{1,3}(z)\big]^{N+2}\big|^q{\rm d}A_{\alpha}(z)}{(1-|\lambda_j|^2)^{q(2+\alpha)/p}}\right)^{\frac{p}{p-q}}<\infty.
\end{equation}
Modifying the proof for the case $p\leq q$, we combine \eqref{equa3.13} and \eqref{equa3.14} to obtain
\begin{equation}\label{equa3.16}
\sum_{j=1}^{\infty}\left(\frac{\int_{D_{\varphi_1}(\lambda_j,2r)}\left|a_1\frac{\varphi_1(w)-\varphi_3(w)}{1-\overline{\lambda}_j\varphi_3(w)}+a_2\frac{\varphi_2(w)-\varphi_3(w)}{1-\overline{\lambda}_j\varphi_3(w)}\big[Q_{\lambda_j}^{1,2}(w)\big]^{N+1}\right|^q{\rm d}A_{\alpha}(w)}{(1-|\lambda_j|^2)^{q(2+\alpha)/p}}\right)^{\frac{p}{p-q}}<\infty.
\end{equation}
And combining \eqref{equa3.14} and \eqref{equa3.15}, we obtain
\begin{equation}\label{equa3.17}
\sum_{j=1}^{\infty}\left(\frac{\int_{D_{\varphi_1}(\lambda_j,2r)}\left|a_1\varphi_1(w)\frac{\varphi_1(w)-\varphi_3(w)}{1-\overline{\lambda}_j\varphi_3(w)}+a_2\varphi_2(w)\frac{\varphi_2(w)-\varphi_3(w)}{1-\overline{\lambda}_j\varphi_3(w)}\big[Q_{\lambda_j}^{1,2}(w)\big]^{N+2}\right|^q{\rm d}A_{\alpha}(w)}{(1-|\lambda_j|^2)^{q(2+\alpha)/p}}\right)^{\frac{p}{p-q}}<\infty.
\end{equation}
Then we combine \eqref{equa3.16} and \eqref{equa3.17} to get
\begin{equation*}
\sum_{j=1}^{\infty}\left(\frac{\int_{D_{\varphi_1}(\lambda_j,2r)}\left|a_1\frac{\varphi_1(w)-\varphi_3(w)}{1-\overline{\lambda}_j\varphi_3(w)}\cdot \frac{\varphi_1(w)-\varphi_2(w)}{1-\overline{\lambda}_j\varphi_2(w)}\right|^q{\rm d}A_{\alpha}(w)}{(1-|\lambda_j|^2)^{q(2+\alpha)/p}}\right)^{\frac{p}{p-q}}<\infty.
\end{equation*}
By \eqref{equa2.3}, we know that $|1-\overline{\lambda}_j\varphi_3|\simeq |1-\overline{\varphi}_1\varphi_3|$ and $|1-\overline{\lambda}_j\varphi_2|\simeq |1-\overline{\varphi}_1\varphi_2|$ on the set $D_{\varphi_1}(\lambda_j,2r)$. Thus, we get 
\begin{equation}\label{equa3.18}
\sum_{j=1}^{\infty}\left(\frac{\int_{D_{\varphi_1}(\lambda_j,2r)}\rho_{1,3}^q(w)\cdot \rho_{1,2}^q(w){\rm d}A_{\alpha}(w)}{(1-|\lambda_j|^2)^{q(2+\alpha)/p}}\right)^{\frac{p}{p-q}}<\infty.
\end{equation}
Then by \eqref{equa2.1} and \eqref{equa2.2}, we get
\begin{equation}\label{equa3.19}
\begin{split}
&\quad \int_{\mathbb{D}}\left(\frac{\int_{D_{\varphi_1}(z,r)}\rho_{1,2}^q(w)\cdot \rho_{1,3}^q(w){\rm d}\,A_{\alpha}(w)}{(1-|z|^2)^{2+\alpha}}\right)^{\frac{p}{p-q}}{\rm d}A_{\alpha}(z)\\
&\leq \sum_{j=1}^{\infty}\int_{D(\lambda_j,r)}\left(\frac{\int_{D_{\varphi_1}(z,r)}\rho_{1,2}^q(w)\cdot \rho_{1,3}^q(w){\rm d}\,A_{\alpha}(w)}{(1-|z|^2)^{2+\alpha}}\right)^{\frac{p}{p-q}}{\rm d}A_{\alpha}(z)\\
&\lesssim \sum_{j=1}^{\infty}\left(\frac{\int_{D_{\varphi_1}(\lambda_j,2r)}\rho_{1,2}^q(w)\cdot \rho_{1,3}^q(w){\rm d}\,A_{\alpha}(w)}{(1-|\lambda_j|^2)^{2+\alpha}}\right)^{\frac{p}{p-q}}\cdot A_{\alpha}(D(\lambda_j,r))\\
&\lesssim \sum_{j=1}^{\infty}\left(\frac{\int_{D_{\varphi_1}(\lambda_j,2r)}\rho_{1,2}^q(w)\cdot \rho_{1,3}^q(w){\rm d}\,A_{\alpha}(w)}{(1-|\lambda_j|^2)^{q(2+\alpha)/p}}\right)^{\frac{p}{p-q}}<\infty.
\end{split}
\end{equation}
By Lemma \ref{lemma2.7}, this means that $\omega_{\varphi_1,q}$ is a $(p,q)$-Carleson measure. Similarly, $\omega_{\varphi_2,q}$ and $\omega_{\varphi_3,q}$ are also $(p,q)$-Carleson measures.

Furthermore, note that
\begin{equation}\label{equa3.20}
\begin{split}
&\quad a_1\frac{\varphi_1-\varphi_3}{1-\overline{\lambda}_j\varphi_3}+a_2\frac{\varphi_2-\varphi_3}{1-\overline{\lambda}_j\varphi_3}(Q_{\lambda_j}^{1,2})^{N+1}\\
&=(a_1+a_2)\frac{\varphi_1-\varphi_3}{1-\overline{\lambda}_j\varphi_3}-a_2\frac{\varphi_1-\varphi_3}{1-\overline{\lambda}_j\varphi_3}\left[1-(Q_{\lambda_j}^{1,2})^{N+1}\right]+a_2\frac{\varphi_2-\varphi_1}{1-\overline{\lambda}_j\varphi_3}(Q_{\lambda_j}^{1,2})^{N+1}.
\end{split}
\end{equation}
And by \eqref{equa2.2} and \eqref{equa2.3}, on the set $D_{\varphi_1}(\lambda_j,2r)$, we have $\big|\frac{\varphi_1-\varphi_3}{1-\overline{\lambda}_j\varphi_3}\big|\simeq \rho_{1,3}$,
\begin{equation}\label{equa3.21}
\Big|\frac{\varphi_1-\varphi_3}{1-\overline{\lambda}_j\varphi_3}\Big|\cdot\left|1-(Q_{\lambda_j}^{1,2})^{N+1}\right|\lesssim \rho_{1,3}\cdot \rho_{1,2},
\end{equation}
and 
\begin{equation*}
\Big|\frac{\varphi_2-\varphi_1}{1-\overline{\lambda}_j\varphi_3}\Big|\cdot \big|Q_{\lambda_j}^{1,2}\big|^{N+1}=\Big|\frac{\varphi_2-\varphi_1}{1-\overline{\lambda}_j\varphi_2}\Big|\cdot\big|Q_{\lambda_j}^{1,3}\big|\cdot \big|Q_{\lambda_j}^{1,2}\big|^N\lesssim \rho_{1,2}.
\end{equation*}
Since $a_1+a_2\neq 0$, we combine \eqref{equa3.16} and \eqref{equa3.18} to obtain
\begin{equation}\label{equa3.22}
\sum_{j=1}^{\infty}\Bigg(\frac{\int_{D_{\varphi_1}(\lambda_j,2r)}\rho_{1,3}^{2q}(w)\,{\rm d}A_{\alpha}(w)}{(1-|\lambda_j|^2)^{q(2+\alpha)/p}}\Bigg)^{\frac{p}{p-q}}<\infty.
\end{equation}
Then modifying the argument as \eqref{equa3.19} yields that
\begin{equation*}
\int_{\mathbb{D}}\Bigg(\frac{\int_{D_{\varphi_1}(z,r)}\rho_{1,3}^{2q}(w)\,{\rm d}A_{\alpha}(w)}{(1-|z|^2)^{2+\alpha}}\Bigg)^{\frac{p}{p-q}}{\rm d}A_{\alpha}(z)<\infty,
\end{equation*}
which means that $(\rho_{1,3}^{2q}{\rm d}A_{\alpha})\circ\varphi_1^{-1}$ is a $(p,q)$-Carleson measure by Lemma \ref{lemma2.7}. Similarly, $(\rho_{2,3}^{2q}{\rm d}A_{\alpha})\circ\varphi_2^{-1}$ is also a $(p,q)$-Carleson measure. The proof is complete.
\end{proof}

\section{Proof of Theorems 1.1 and 1.2}

In this section, we present the proof of Theorems \ref{theorem1.1} and \ref{theorem1.2}. In fact, for Theorem 1.1, we will prove a more detailed version. Before that, we decompose the measure $\mu_{\varphi_i,q}(i=1,2,3)$ defined in the introduction into two parts as follows:
\[
    \mu_{\varphi_1,q}:=\mu_{\varphi_1,q}^{1,2}+\mu_{\varphi_1,q}^{1,3},
\]
where $\mu_{\varphi_1,q}^{1,2}=(\rho_{1,2}^{2q}{\rm d}A_{\alpha})\circ\varphi_1^{-1}$ and $\mu_{\varphi_1,q}^{1,3}=(\rho_{1,3}^{2q}{\rm d}A_{\alpha})\circ\varphi_1^{-1}$. Measures $\mu_{\varphi_2,q}$ and $\mu_{\varphi_3,q}$ are decomposed similarly.

\subsection{Proof of Theorem 1.1}

The proof of Theorem 1.1 will be divided into two cases: $p\leq q$ and $p>q$. We first consider the case $p\leq q$.

\begin{theorem}\label{theorem4.1}
Let $\alpha>-1$, $0<p\leq q<\infty$ and $a_1, a_2, a_3\in\mathbb{C}\backslash \{0\}$. Let $\varphi_1,\varphi_2,\varphi_3\in S(\mathbb{D})$. Then the following statements are equivalent.
\begin{itemize}
\item[(a)] $a_1C_{\varphi_1}+a_2C_{\varphi_2}+a_3C_{\varphi_3}: A_{\alpha}^p(\mathbb{D})\to A_{\alpha}^q(\mathbb{D})$ is bounded (compact, resp.);
\item[(b)] $\mu_{\varphi_1,q}$, $\mu_{\varphi_2,q}$, $\mu_{\varphi_3,q}$ and $\sigma_{q,r}$ are (vanishing, resp.) $(p,q)$-Carleson measures;
\item[(c)] $\mu_{\varphi_1,q}$, $\mu_{\varphi_2,q}^{2,1}$, $\mu_{\varphi_3,q}^{3,1}$ and $\sigma_{\varphi_1,q,r}$ are (vanishing, resp.) $(p,q)$-Carleson measures;
\item[(d)] $\mu_{\varphi_2,q}$, $\mu_{\varphi_1,q}^{1,2}$, $\mu_{\varphi_3,q}^{3,2}$ and $\sigma_{\varphi_2,q,r}$ are (vanishing, resp.) $(p,q)$-Carleson measures;
\item[(e)] $\mu_{\varphi_3,q}$, $\mu_{\varphi_1,q}^{1,3}$, $\mu_{\varphi_2,q}^{2,3}$ and $\sigma_{\varphi_3,q,r}$ are (vanishing, resp.) $(p,q)$-Carleson measures.
\end{itemize}
\end{theorem}

\begin{proof}
It is clear that $(b)$ implies $(c)$, $(d)$ and $(e)$. We will complete the proof by proving $(a)\Rightarrow (b)$ and $(c)\Rightarrow (a)$. Then $(d)\Rightarrow (a)$ and $(e)\Rightarrow(a)$ are similar.

$\bullet (c)\Rightarrow (a)$. {\it Boundedness}: Given $r>0$, choose $r_1>2r$ satisfying \eqref{equa2.5}. Assume $\mu_{\varphi_1,q}$, $\mu_{\varphi_2,q}^{2,1}$, $\mu_{\varphi_3,q}^{3,1}$ and $\sigma_{\varphi_1,q,r}$ are $(p,q)$-Carleson measures. For any $f\in A_{\alpha}^p(\mathbb{D})$, we write
\begin{equation*}
\begin{split}
&\quad \left\|(a_1C_{\varphi_1}+a_2C_{\varphi_2}+a_3C_{\varphi_3})f\right\|_q^q\\
&=\Bigg(\int_{G_{1,r}}+\int_{E_{1,r}}+\int_{K_{1,r}^{1,2}}+\int_{K_{1,r}^{1,3}}\Bigg)\left|(a_1C_{\varphi_1}+a_2C_{\varphi_2}+a_3C_{\varphi_3})f(z)\right|^q\,{\rm d}A_{\alpha}(z),
\end{split}
\end{equation*}
where 
\[
    G_{1,r}=\{z:\,\beta_{1,2}(z)<r,\,\beta_{1,3}(z)<r\},\quad E_{1,r}=\{z:\,\beta_{1,2}(z)>r,\,\beta_{1,3}(z)>r\},
\]
\[
    K_{1,r}^{1,2}=\{z:\,\beta_{1,2}(z)>r,\,\beta_{1,3}(z)<r\},\quad K_{1,r}^{1,3}=\{z:\,\beta_{1,2}(z)<r,\,\beta_{1,3}(z)>r\}.
\]
Now we estimate each part of the above integral separately. For brevity, set 
\[
    \Phi(z)=\frac{\big|a_1\varphi_1(z)+a_2\varphi_2(z)+a_3\varphi_3(z)\big|^q}{(1-|\varphi_1(z)|^2)^q},\quad \Psi(z)=\left[|a_2|\rho_{1,2}^2(z)+|a_3|\rho_{1,3}^{2}(z)\right]^q.
\]
Using Lemma \ref{lemma2.2}, Fubini's Theorem and \eqref{equa2.2}, we obtain
\begin{equation}\label{equa4.1}
\begin{split}
&\quad \int_{G_{1,r}}\left|(a_1C_{\varphi_1}+a_2C_{\varphi_2}+a_3C_{\varphi_3})f(z)\right|^q{\rm d}A_{\alpha}(z)\\
&\lesssim \int_{G_{1,r}}\left(\frac{\Phi(z)+\Psi(z)}{(1-|\varphi_1(z)|^2)^{2+\alpha}}\int_{D(\varphi_1(z),r_1)}|f(w)|^q{\rm d}A_{\alpha}(w)\right){\rm d}A_{\alpha}(z)\\
&\lesssim \int_{\mathbb{D}}|f(w)|^q\left(\frac{\int_{D_{\varphi_1}(w,r_1)}\left[\Phi(z)\chi-{1,r}(z)+\rho_{1,2}^{2q}(z)+\rho_{1,3}^{2q}(z)\right]{\rm d}A_{\alpha}(z)}{(1-|w|^2)^{2+\alpha}}\right){\rm d}A_{\alpha}(w)\\
&=\int_{\mathbb{D}}|f(w)|^q\mathcal{M}_{r_1}(\mu_{\varphi_1,q}+\sigma_{\varphi_1,q,r})(w){\rm d}A_{\alpha}(w).
\end{split}
\end{equation}
Note that $\rho_{1,2}\geq \tanh(r)$ and $\rho_{1,3}\geq\tanh(r)$ on the set $E_{1,r}$. So we have
\begin{equation*}
\begin{split}
&\quad \int_{E_{1,r}}\left|(a_1C_{\varphi_1}+a_2C_{\varphi_2}+a_3C_{\varphi_3})f(z)\right|^q{\rm d}A_{\alpha}(z)\\
&\lesssim \int_{E_{1,r}}\left[|a_1|^q(\rho_{1,2}^{2q}+\rho_{1,3}^{2q})|f\circ\varphi_1|^q+|a_2|^q\rho_{1,2}^{2q}|f\circ\varphi_2|^q+|a_3|^q\rho_{1,3}^{2q}|f\circ\varphi_3|^q\right]{\rm d}A_{\alpha}.
\end{split}
\end{equation*}
By \eqref{equa2.4}, \eqref{equa2.2} and Fubini's Theorem, we get
\begin{equation*}
\begin{split}
&\quad \int_{E_{1,r}}\left[|a_1|^q\big(\rho_{1,2}^{2q}(z)+\rho_{1,3}^{2q}(z)\big)\right]\left|f(\varphi_1(z))\right|^q{\rm d}A_{\alpha}(z)\\
&\lesssim \int_{E_{1,r}}\left(\frac{\rho_{1,2}^{2q}(z)+\rho_{1,3}^{2q}(z)}{(1-|\varphi_1(z)|^2)^{2+\alpha}}\int_{D(\varphi_1(z),r_1)}|f(w)|^q{\rm d}A_{\alpha}(w)\right){\rm d}A_{\alpha}(z)\\
&\lesssim \int_{\mathbb{D}}|f(w)|^q\left(\frac{\int_{D_{\varphi_1}(w,r_1)}\left[\rho_{1,2}^{2q}(z)+\rho_{1,3}^{2q}(z)\right]{\rm d}A_{\alpha}(z)}{(1-|w|^2)^{2+\alpha}}\right){\rm d}A_{\alpha}(w)\\
&=\int_{\mathbb{D}}|f(w)|^q\mathcal{M}_{r_1}(\mu_{\varphi_1,q})(w){\rm d}A_{\alpha}(w).
\end{split}
\end{equation*}
Similarly,
\begin{equation*}
\int_{E_{1,r}}|a_2|^q\rho_{1,2}^{2q}(z)\cdot |f(\varphi_2(z))|^q{\rm d}A_{\alpha}(z)\lesssim \int_{\mathbb{D}}|f(w)|^q\cdot \mathcal{M}_{r_1}(\mu_{\varphi_2,q}^{2,1})(w)\,{\rm d}A_{\alpha}(w),
\end{equation*}
and
\begin{equation*}
\int_{E_{1,r}}|a_3|^q\rho_{1,3}^{2q}(z)\cdot |f(\varphi_3(z))|^q{\rm d}A_{\alpha}(z)\lesssim \int_{\mathbb{D}}|f(w)|^q\cdot\mathcal{M}_{r_1}(\mu_{\varphi_3,q}^{3,1})(w)\,{\rm d}A_{\alpha}(w).
\end{equation*}
Therefore,
\begin{equation}\label{equa4.2}
\begin{split}
&\quad \int_{E_{1,r}}\left|(a_1C_{\varphi_1}+a_2C_{\varphi_2}+a_3C_{\varphi_3})f(z)\right|^q{\rm d}A_{\alpha}(z)\\
&\lesssim \int_{\mathbb{D}}|f(w)|^q\cdot\mathcal{M}_{r_1}(\mu_{\varphi_1,q}+\mu_{\varphi_2,q}^{2,1}+\mu_{\varphi_3,q}^{3,1})(w)\,{\rm d}A_{\alpha}(w).
\end{split}
\end{equation}

Next we estimate the integral over $K_{1,r}^{1,2}$ and $K_{1,r}^{1,3}$. By Lemma \ref{lemma2.1}, for $z\in K_{1,r}^{1,2}$, we have
\begin{equation*}
|f(\varphi_1(z))-f(\varphi_3(z))|^q\lesssim \frac{\rho_{1,3}^q(z)}{(1-|\varphi_1(z)|^2)^{2+\alpha}}\int_{D(\varphi_1(z),r_1)}|f(w)|^q\,{\rm d}A_{\alpha}(w).
\end{equation*}
This, together with Fubini's Theorem and \eqref{equa2.2}, implies that
\begin{equation*}
\begin{split}
&\quad \int_{K_{1,r}^{1,2}}\left|f(\varphi_1(z))-f(\varphi_3(z))\right|^q\,{\rm d}A_{\alpha}(z)\\
&\lesssim \int_{K_{1,r}^{1,2}}\left(\frac{\rho_{1,2}^q(z)\cdot \rho_{1,3}^q(z)}{(1-|\varphi_1(z)|^2)^{2+\alpha}}\int_{D(\varphi_1(z),r_1)}|f(w)|^q\,{\rm d}A_{\alpha}(w)\right){\rm d}A_{\alpha}(z)\\
&\lesssim \int_{\mathbb{D}}|f(w)|^q\left(\frac{\int_{D_{\varphi_1}(w,r_1)}\left[\rho_{1,2}^{2q}(z)+\rho_{1,3}^{2q}(z)\right]{\rm d}A_{\alpha}(z)}{(1-|w|^2)^{2+\alpha}}\right){\rm d}A_{\alpha}(w)\\
&=\int_{\mathbb{D}}|f(w)|^q\cdot\mathcal{M}_{r_1}(\mu_{\varphi_1,q})(w)\,{\rm d}A_{\alpha}(w).
\end{split}
\end{equation*}
Therefore,
\begin{equation}\label{equa4.3}
\begin{split}
&\quad \int_{K_{1,r}^{1,2}}\left|(a_1C_{\varphi_1}+a_2C_{\varphi_2}+a_3C_{\varphi_3})f(z)\right|^q\,{\rm d}A_{\alpha}(z)\\
&\lesssim \int_{K_{1,r}^{1,2}}\left[|a_2|^q\rho_{1,2}^q\big(|f\circ\varphi_1|^q+|f\circ\varphi_2|^q\big)+|a_3|^q|f\circ\varphi_3-f\circ\varphi_1|^q\right]\,{\rm d}A_{\alpha}\\
&\lesssim \int_{\mathbb{D}}|f(w)|^q\cdot \mathcal{M}_{r_1}(\mu_{\varphi_1,q}+\mu_{\varphi_2,q}^{2,1})(w)\,{\rm d}A_{\alpha}(w).
\end{split}
\end{equation}
Similarly, 
\begin{equation}\label{equa4.4}
\begin{split}
&\quad \int_{K_{1,r}^{1,3}}\left|(a_1C_{\varphi_1}+a_2C_{\varphi_2}+a_3C_{\varphi_3})f(z)\right|^q\,{\rm d}A_{\alpha}(z)\\
&\lesssim \int_{\mathbb{D}}|f(w)|^q\cdot \mathcal{M}_{r_1}(\mu_{\varphi_1,q}+\mu_{\varphi_3,q}^{3,1})(w)\,{\rm d}A_{\alpha}(w).
\end{split}
\end{equation}
Putting \eqref{equa4.1}, \eqref{equa4.2}, \eqref{equa4.3} and \eqref{equa4.4} together, and using \eqref{equa2.4}, we conclude that
\begin{equation}\label{equa4.5}
\begin{split}
&\quad \left\|(a_1C_{\varphi_1}+a_2C_{\varphi_2}+a_3C_{\varphi_3})f\right\|_q^q\\
&\lesssim \int_{\mathbb{D}}|f(z)|^q\cdot \mathcal{M}_{r_1}(\mu_{\varphi_1,q}+\mu_{\varphi_2,q}^{2,1}+\mu_{\varphi_3,q}^{3,1}+\sigma_{\varphi_1,q,r})(z)\,{\rm d}A_{\alpha}(z)\\
&\lesssim \|f\|_{p}^{q-p}\cdot \int_{\mathbb{D}}|f(z)|^p\cdot \mathcal{M}_{r_1,\frac{q}{p}}(\mu_{\varphi_1,q}+\mu_{\varphi_2,q}^{2,1}+\mu_{\varphi_3,q}^{3,1}+\sigma_{\varphi_1,q,r})(z)\,{\rm d}A_{\alpha}(z)\\
&\leq \|f\|_p^q\cdot \sup_{z\in\mathbb{D}}\mathcal{M}_{r_1,\frac{q}{p}}(\mu_{\varphi_1,q}+\mu_{\varphi_2,q}^{2,1}+\mu_{\varphi_3,q}^{3,1}+\sigma_{\varphi_1,q,r})(z).
\end{split}
\end{equation}
Thus, $\mu_{\varphi_1,q}$, $\mu_{\varphi_2,q}^{2,1}$, $\mu_{\varphi_3,q}^{3,1}$ and $\sigma_{\varphi_1,q,r}$ being $(p,q)$-Carleson measures implies the boundedness of $a_1C_{\varphi_1}+a_2C_{\varphi_2}+a_3C_{\varphi_3}$ from $A_{\alpha}^p(\mathbb{D})$ to $A_{\alpha}^q(\mathbb{D})$.

{\it Compactness}: Assume $\mu_{\varphi_1,q}$, $\mu_{\varphi_2,q}^{2,1}$, $\mu_{\varphi_3,q}^{3,1}$ and $\sigma_{\varphi_1,q,r}$ are vanishing $(p,q)$-Carleson measures. By Lemma \ref{lemma2.7}, for any $\varepsilon>0$, we can choose $\delta\in (0,1)$ such that
\begin{equation*}
\sup_{|z|>\delta}\mathcal{M}_{r_1,\frac{q}{p}}(\mu_{\varphi_1,q}+\mu_{\varphi_2,q}^{2,1}+\mu_{\varphi_3,q}^{3,1}+\sigma_{\varphi_1,q,r})(z)<\varepsilon.
\end{equation*}
Let $\{f_n\}$ be any bounded sequence in $A_{\alpha}^p(\mathbb{D})$ that converges to 0 uniformly on compact subsets of $\mathbb{D}$. Assume $\|f_n\|_p\leq 1$ for each $n$. It follows from \eqref{equa4.5} that
\begin{equation*}
\begin{split}
&\quad \left\|(a_1C_{\varphi_1}+a_2C_{\varphi_2}+a_3C_{\varphi_3})f_n\right\|_q^q\\
&\lesssim \|f_n\|_p^{q-p}\cdot\int_{\mathbb{D}}|f_n(z)|^p\cdot \mathcal{M}_{r_1,\frac{q}{p}}(\mu_{\varphi_1,q}+\mu_{\varphi_2,q}^{2,1}+\mu_{\varphi_3,q}^{3,1}+\sigma_{\varphi_1,q,r})(z)\,{\rm d}A_{\alpha}(z)\\
&\lesssim \left(\int_{|z|\leq \delta}+\int_{|z|>\delta}\right)|f_n(z)|^p\cdot \mathcal{M}_{r_1,\frac{q}{p}}(\mu_{\varphi_1,q}+\mu_{\varphi_2,q}^{2,1}+\mu_{\varphi_3,q}^{3,1}+\sigma_{\varphi_1,q,r})(z)\,{\rm d}A_{\alpha}(z).
\end{split}
\end{equation*}
Clearly,
\begin{equation*}
\begin{split}
&\quad \int_{|z|\leq \delta}|f_n(z)|^p\cdot \mathcal{M}_{r_1,\frac{q}{p}}(\mu_{\varphi_1,q}+\mu_{\varphi_2,q}^{2,1}+\mu_{\varphi_3,q}^{3,1}+\sigma_{\varphi_1,q,r})(z)\,{\rm d}A_{\alpha}(z)\\
&\leq \sup_{z\in\mathbb{D}}\mathcal{M}_{r_1,\frac{q}{p}}(\mu_{\varphi_1,q}+\mu_{\varphi_2,q}^{2,1}+\mu_{\varphi_3,q}^{3,1}+\sigma_{\varphi_1,q,r})(z)\cdot \int_{|z|\leq \delta}|f_n(z)|^p\,{\rm d}A_{\alpha}(z)\to 0.
\end{split}
\end{equation*}
And
\begin{equation*}
\begin{split}
&\quad \int_{|z|> \delta}|f_n(z)|^p\cdot \mathcal{M}_{r_1,\frac{q}{p}}(\mu_{\varphi_1,q}+\mu_{\varphi_2,q}^{2,1}+\mu_{\varphi_3,q}^{3,1}+\sigma_{\varphi_1,q,r})(z)\,{\rm d}A_{\alpha}(z)\\
&\leq \sup_{|z|>\delta}\mathcal{M}_{r_1,\frac{q}{p}}(\mu_{\varphi_1,q}+\mu_{\varphi_2,q}^{2,1}+\mu_{\varphi_3,q}^{3,1}+\sigma_{\varphi_1,q,r})(z)\cdot \int_{\mathbb{D}}|f_n(z)|^p\,{\rm d}A_{\alpha}(z)\leq \varepsilon.
\end{split}
\end{equation*}
Hence, $\limsup\limits_{n\to\infty}\|(a_1C_{\varphi_1}+a_2C_{\varphi_2}+a_3C_{\varphi_3})f_n\|_q^q\lesssim \varepsilon$, which shows the compactness of $a_1C_{\varphi_1}+a_2C_{\varphi_2}+a_3C_{\varphi_3}$ by Lemma \ref{lemma2.5}.

$\bullet (a)\Rightarrow (b)$. {\it Boundedness}: Assume $a_1C_{\varphi_1}+a_2C_{\varphi_2}+a_3C_{\varphi_3}: A_{\alpha}^p(\mathbb{D})\to A_{\alpha}^q(\mathbb{D})$ is bounded, then by \ref{theorem3.1}, we get $\mu_{\varphi_1,q}=\big[(\rho_{1,2}^{2q}+\rho_{1,3}^{2q}){\rm d}A_{\alpha}\big]\circ\varphi_1^{-1}$ is a $(p,q)$-Carleson measure, since $a_1+a_2\neq 0$ and $a_1+a_3\neq 0$. Similarly, $\mu_{\varphi_2,q}$ and $\mu_{\varphi_3,q}$ are also $(p,q)$-Carleson measures.

On the other hand, from \eqref{equa3.5}, \eqref{equa3.8}, \eqref{equa3.9} and \eqref{equa3.10}, we conclude that
\begin{equation}\label{equa4.6}
\sup_{z\in\mathbb{D}}\frac{\int_{D_{\varphi_1}(z,r)}\left|(a_1+a_2)\frac{\varphi_1(w)-\varphi_3(w)}{1-\overline{z}\varphi_3(w)}+a_2\frac{\varphi_2(w)-\varphi_1(w)}{1-\overline{z}\varphi_3(w)}\big[Q_z^{1,2}(w)\big]^{N+1}\right|^q\,{\rm d}A_{\alpha}(w)}{(1-|z|^2)^{q(2+\alpha)/p}}<\infty.
\end{equation}
Note that 
\begin{equation*}
\begin{split}
&\quad (a_1+a_2)\frac{\varphi_1(w)-\varphi_3(w)}{1-\overline{z}\varphi_3(w)}+a_2\frac{\varphi_2(w)-\varphi_1(w)}{1-\overline{z}\varphi_3(w)}\big[Q_z^{1,2}(w)\big]^{N+1}\\
&=a_2\frac{\varphi_2(w)-\varphi_1(w)}{1-\overline{z}\varphi_3(w)}+a_3\frac{\varphi_3(w)-\varphi_1(w)}{1-\overline{z}\varphi_3(w)}+a_2\frac{\varphi_2(w)-\varphi_1(w)}{1-\overline{z}\varphi_3(w)}\left[\big(Q_z^{1,2}(w)\big)^{N+1}-1\right].
\end{split}
\end{equation*}
When $w\in D_{\varphi_1}(z,r)\cap G_{1,r}$, by \eqref{equa2.2} and \eqref{equa2.3}, we have
\begin{equation*}
|1-\overline{z}\varphi_3(w)|\simeq |1-\overline{\varphi_1(w)}\varphi_3(w)|\simeq 1-|\varphi_1(w)|^2\simeq |1-\overline{\varphi_1(w)}\varphi_2(w)|\simeq |1-\overline{z}\varphi_2(w)|.
\end{equation*}
It follows that
\begin{equation*}
\Big|\frac{\varphi_2(w)-\varphi_1(w)}{1-\overline{z}\varphi_3(w)}\Big|\cdot \left|\big(Q_z^{1,2}(w)\big)^{N+1}-1\right|\lesssim \rho_{1,2}^2(w).
\end{equation*}
This, along with \eqref{equa4.6} and the fact that $(\rho_{1,2}^{2q}{\rm d}A_{\alpha})\circ\varphi_1^{-1}$ is a $(p,q)$-Carleson measure, implies that
\begin{equation}\label{equa4.7}
\begin{split}
&\quad \sup_{z\in\mathbb{D}}\frac{\int_{D_{\varphi_1}(z,r)\cap G_{1,r}}\left|a_2\frac{\varphi_2(w)-\varphi_1(w)}{1-\overline{z}\varphi_3(w)}+a_3\frac{\varphi_3(w)-\varphi_1(w)}{1-\overline{z}\varphi_3(w)}\right|^q{\rm d}A_{\alpha}(w)}{(1-|z|^2)^{q(2+\alpha)/p}}\\
&\simeq \sup_{z\in\mathbb{D}}\frac{\int_{D_{\varphi_1}(z,r)}\frac{|a_1\varphi_1(w)+a_2\varphi_2(w)+a_3\varphi_3(w)|^q}{(1-|\varphi_1(w)|^2)^q}\chi_{1,r}(w)\,{\rm d}A_{\alpha}(w)}{(1-|z|^2)^{q(2+\alpha)/p}}<\infty.
\end{split}
\end{equation}
Thus, by Lemma \ref{lemma2.7}, $\sigma_{\varphi_1,q,r}$ is a $(p,q)$-Carleson measure. Similarly, $\sigma_{\varphi_2,q,r}$ and $\sigma_{\varphi_3,q,r}$ are also $(p,q)$-Carleson measures. Then $\sigma_{q,r}=\sigma_{\varphi_1,q,r}+\sigma_{\varphi_2,q,r}+\sigma_{\varphi_3,q,r}$ is a $(p,q)$-Carleson measure.

{\it Compactness}: The proof for the compactness part is just a modification. In fact, if $a_1C_{\varphi_1}+a_2C_{\varphi_2}+a_3C_{\varphi_3}: A_{\alpha}^p(\mathbb{D})\to A_{\alpha}^q(\mathbb{D})$ is compact, then by Lemma \ref{lemma2.5}, we have
\begin{equation*}
\lim\limits_{|z|\to 1^-}\left\|(a_1C_{\varphi_1}+a_2C_{\varphi_2}+a_3C_{\varphi_3})f_{z,N,p}^{[k]}\right\|_q=0,\quad k\in\mathbb{N}.
\end{equation*}
And by Theorem 3.1, we obtain that each $\mu_{\varphi_i,q}$, $i=1,2,3$, is a vanishing $(p,q)$-Carleson measure. Then proceeding by an analogy with \eqref{equa4.6} and \eqref{equa4.7}, replacing ``$\sup\limits_{z\in\mathbb{D}}$'' by ``$\lim\limits_{|z|\to 1^-}$'' and replacing ``$<\infty$'' by ``$=0$'', respectively, in the corresponding arguments, one gets that $\sigma_{q,r}$ is also a vanishing $(p,q)$-Carleson measure. The proof is complete.
\end{proof}

We next turn to the case $p>q$. We also provide a more detailed version as follows.

\begin{theorem}\label{theorem4.2}
Let $\alpha>-1$, $0<q<p<\infty$ and $a_1, a_2, a_3\in\mathbb{C}\backslash\{0\}$ with $a_1+a_2+a_3=0$. Suppose $\varphi_1, \varphi_2, \varphi_3\in S(\mathbb{D})$, then the following statements are equivalent.
\begin{itemize}
\item[(a)] $a_1C_{\varphi_1}+a_2C_{\varphi_2}+a_3C_{\varphi_3}: A_{\alpha}^p(\mathbb{D})\to A_{\alpha}^q(\mathbb{D})$ is bounded;
\item[(b)] $a_1C_{\varphi_1}+a_2C_{\varphi_2}+a_3C_{\varphi_3}: A_{\alpha}^p(\mathbb{D})\to A_{\alpha}^q(\mathbb{D})$ is compact;
\item[(c)]
$\mu_{\varphi_1,q}$, $\mu_{\varphi_2,q}$, $\mu_{\varphi_3,q}$ and $\sigma_{q,r}$ are all $(p,q)$-Carleson measures;
\item[(d)] $\mu_{\varphi_1,q}$, $\mu_{\varphi_2,q}$, $\mu_{\varphi_3,q}$ and $\sigma_{q,r}$ are all vanishing $(p,q)$-Carleson measures;
\item[(e)] $\mu_{\varphi_1,q}$, $\mu_{\varphi_2,q}^{2,1}$, $\mu_{\varphi_3,q}^{3,1}$ and $\sigma_{\varphi_1,q,r}$ are all $(p,q)$-Carleson measures; 
\item[(f)] $\mu_{\varphi_1,q}$, $\mu_{\varphi_2,q}^{2,1}$, $\mu_{\varphi_3,q}^{3,1}$ and $\sigma_{\varphi_1,q,r}$ are all vanishing $(p,q)$-Carleson measures.
\end{itemize}
\end{theorem}

\begin{proof}
It is obvious that $(b)\Rightarrow (a)$, $(c)\Rightarrow(e)$ and $(d)\Rightarrow (f)$. By Lemma \ref{lemma2.7}, $(c)$ is equivalent to $(d)$, and $(e)$ is equivalent to $(f)$. We complete  the proof by showing that $(a)\Rightarrow (c)$ and $(e)\Rightarrow (b)$.

$\bullet (a)\Rightarrow (c)$. Assume $a_1C_{\varphi_1}+a_2C_{\varphi_2}+a_3C_{\varphi_3}$ is bounded from $A_{\alpha}^p(\mathbb{D})$ to $A_{\alpha}^q(\mathbb{D})$, then Theorem \ref{theorem3.1} implies that $\mu_{\varphi_i,q}$ is a $(p,q)$-Carleson measure for each $i=1,2,3$.

And by \eqref{equa3.16}, \eqref{equa3.18}, \eqref{equa3.20} and \eqref{equa3.21}, we obtain
\begin{equation*}
\sum_{j=1}^{\infty}\left(\frac{\int_{D_{\varphi_1}(\lambda_j,2r)}\left|(a_1+a_2)\frac{\varphi_1(w)-\varphi_3(w)}{1-\overline{\lambda}_j\varphi_3(w)}+a_2\frac{\varphi_2(w)-\varphi_1(w)}{1-\overline{\lambda}_j\varphi_3(w)}\big[Q_{\lambda_j}^{1,2}(w)\big]^{N+1}\right|^q\,{\rm d}A_{\alpha}(w)}{(1-|\lambda_j|^2)^{q(2+\alpha)/p}}\right)^{\frac{p}{p-q}}<\infty.
\end{equation*}
Then by \eqref{equa2.1} and \eqref{equa2.2}, we get
\begin{equation}\label{equa4.8}
\begin{split}
&\quad \int_{\mathbb{D}}\left(\frac{\int_{D_{\varphi_1}(z,r)}\left|(a_1+a_2)\frac{\varphi_1(w)-\varphi_3(w)}{1-\overline{\lambda}_j\varphi_3(w)}+a_2\frac{\varphi_2(w)-\varphi_1(w)}{1-\overline{\lambda}_j\varphi_3(w)}\big[Q_{\lambda_j}^{1,2}(w)\big]^{N+1}\right|^q{\rm d}A_{\alpha}(w)}{(1-|z|^2)^{2+\alpha}}\right)^{\frac{p}{p-q}}{\rm d}A_{\alpha}(z)\\
&\leq \sum_{j=1}^{\infty}\int_{D(\lambda_j,r)}\left(\frac{\int_{D_{\varphi_1}(z,r)}\left|(a_1+a_2)\frac{\varphi_1-\varphi_3}{1-\overline{\lambda}_j\varphi_3}+a_2\frac{\varphi_2-\varphi_1}{1-\overline{\lambda}_j\varphi_3}(Q_{\lambda_j}^{1,2})^{N+1}\right|^q{\rm d}A_{\alpha}}{(1-|z|^2)^{2+\alpha}}\right)^{\frac{p}{p-q}}{\rm d}A_{\alpha}\\
&\lesssim \sum_{j=1}^{\infty}\left(\frac{\int_{D_{\varphi_1}(\lambda_j,2r)}\left|(a_1+a_2)\frac{\varphi_1-\varphi_3}{1-\overline{\lambda}_j\varphi_3}+a_2\frac{\varphi_2-\varphi_1}{1-\overline{\lambda}_j\varphi_3}(Q_{\lambda_j}^{1,2})^{N+1}\right|^q{\rm d}A_{\alpha}}{(1-|\lambda_j|^2)^{2+\alpha}}\right)^{\frac{p}{p-q}}\cdot A_{\alpha}(D(\lambda_j,r))\\
&\lesssim \sum_{j=1}^{\infty}\left(\frac{\int_{D_{\varphi_1}(\lambda_j,2r)}\left|(a_1+a_2)\frac{\varphi_1-\varphi_3}{1-\overline{\lambda}_j\varphi_3}+a_2\frac{\varphi_2-\varphi_3}{1-\overline{\lambda}_j\varphi_3}(Q_{\lambda_j}^{1,2})^{N+1}\right|^q{\rm d}A_{\alpha}}{(1-|\lambda_j|^2)^{q(2+\alpha)/p}}\right)^{\frac{p}{p-q}}<\infty.
\end{split}
\end{equation}
Note that 
\begin{equation}\label{equa4.9}
\begin{split}
&\quad (a_1+a_2)\frac{\varphi_1-\varphi_3}{1-\overline{\lambda}_j\varphi_3}+a_2\frac{\varphi_2-\varphi_1}{1-\overline{\lambda}_j\varphi_3}(Q_{\lambda_j}^{1,2})^{N+1}\\
&=a_2\frac{\varphi_2-\varphi_1}{1-\overline{\lambda}_j\varphi_3}+a_3\frac{\varphi_3-\varphi_1}{1-\overline{\lambda}_j\varphi_3}+a_2\frac{\varphi_2-\varphi_1}{1-\overline{\lambda}_j\varphi_3}\left[(Q_{\lambda_j}^{1,2})^{N+1}-1\right].
\end{split}
\end{equation}
On the set $D_{\varphi_1}(\lambda_j,2r)\cap G_{1,r}$, by \eqref{equa2.2} and \eqref{equa2.3}, we have
\begin{equation*}
|1-\overline{\lambda}_j\varphi_3|\simeq |1-\overline{\varphi_1}\varphi_3|\simeq 1-|\varphi_1|^2\simeq |1-\overline{\varphi_1}\varphi_2|\simeq |1-\overline{\lambda}_j\varphi_2|.
\end{equation*}
It follows that
\begin{equation*}
\left|\frac{\varphi_2-\varphi_1}{1-\overline{\lambda}_j\varphi_3}\right|\cdot\left|(Q_{\lambda_j}^{1,2})^{N+1}-1\right|\lesssim \rho_{1,2}^2.
\end{equation*}
This, together with \eqref{equa4.8}, \eqref{equa4.9} and the fact that $(\rho_{1,2}^{2q}{\rm d}A_{\alpha})\circ\varphi_1^{-1}$ is a $(p,q)$-Carleson measure, implies that 
\begin{equation*}
\int_{\mathbb{D}}\left(\frac{\int_{D_{\varphi_1}(z,r)\cap G_{1,r}}\frac{|a_1\varphi_1(w)+a_2\varphi_2(w)+a_3\varphi_3(w)|^q}{(1-|\varphi_1(w)|^2)^q}{\rm d}A_{\alpha}(w)}{(1-|z|^2)^{2+\alpha}}\right)^{\frac{p}{p-q}}{\rm d}A_{\alpha}(z)<\infty.
\end{equation*}
Thus, by Lemma \ref{lemma2.7}, $\sigma_{\varphi_1,q,r}$ is a $(p,q)$-Carleson measure. Similarly, $\sigma_{\varphi_2,q,r}$ and $\sigma_{\varphi_3,q,r}$ are also $(p,q)$-Carleson measures. Consequently, $\sigma_{q,r}=\sigma_{\varphi_1,q,r}+\sigma_{\varphi_2,q,r}+\sigma_{\varphi_3,q,r}$ is a $(p,q)$-Carleson measure.

$\bullet (e)\Rightarrow (b)$. Assume $\mu_{\varphi_1,q}$, $\mu_{\varphi_2,q}^{2,1}$, $\mu_{\varphi_3,q}^{3,1}$ and $\sigma_{\varphi_1,q,r}$ are all $(p,q)$-Carleson measures for some $r>0$. Choose $r_1>2r$ satisfying \eqref{equa2.5}. By Lemma \ref{lemma2.7}, for any $\varepsilon>0$, there exists $\delta_0\in (0,1)$ such that
\begin{equation*}
\left(\int_{|z|>\delta_0}\left[\mathcal{M}_{r_1}(\mu_{\varphi_1,q}+\mu_{\varphi_2,q}^{2,1}+\mu_{\varphi_3,q}^{3,1}+\sigma_{\varphi_1,q,r})(z)\right]^{\frac{p}{p-q}}{\rm d}A_{\alpha}(z)\right)^{\frac{p-q}{p}}<\varepsilon.
\end{equation*}

Let $\{f_n\}$ be any bounded sequence in $A_{\alpha}^p(\mathbb{D})$ that converges to 0 uniformly on compact subsets of $\mathbb{D}$. By \eqref{equa4.5}, we have
\begin{equation*}
\begin{split}
&\quad \left\|(a_1C_{\varphi_1}+a_2C_{\varphi_2}+a_3C_{\varphi_3})f_n\right\|_q^q\\
&\lesssim \left(\int_{|z|\leq \delta_0}+\int_{|z|>\delta_0}\right)|f_n(z)|^q\cdot\mathcal{M}_{r_1}(\mu_{\varphi_1,q}+\mu_{\varphi_2,q}^{2,1}+\mu_{\varphi_3,q}^{3,1}+\sigma_{\varphi_1,q,r})(z)\,{\rm d}A_{\alpha}(z).
\end{split}
\end{equation*}
Clearly, the integral over the set $\{|z|\leq \delta_0\}$ tends to 0. Furthermore, by H${\rm \ddot{o}}$lder's inequality, we obtain
\begin{equation*}
\begin{split}
&\quad \int_{|z|>\delta_0}|f_n(z)|^q\cdot \mathcal{M}_{r_1}(\mu_{\varphi_1,q}+\mu_{\varphi_2,q}^{2,1}+\mu_{\varphi_3,q}^{3,1}+\sigma_{\varphi_1,q,r})(z)\,{\rm d}A_{\alpha}(z)\\
&\leq\left(\int_{\mathbb{D}}|f_n(z)|^p{\rm d}A_{\alpha}(z)\right)^{\frac{q}{p}}\left(\int_{|z|>\delta_0}\left[\mathcal{M}_{r_1}(\mu_{\varphi_1,q}+\mu_{\varphi_2,q}^{2,1}+\mu_{\varphi_3,q}^{3,1}+\sigma_{\varphi_1,q,r})(z)\right]^{\frac{p}{p-q}}\,{\rm d}A_{\alpha}(z)\right)^{\frac{p-q}{p}}\\
&\lesssim \varepsilon.
\end{split}
\end{equation*}
Consequently, 
\[
    \limsup\limits_{n\to\infty}\left\|(a_1C_{\varphi_1}+a_2C_{\varphi_2}+a_3C_{\varphi_3})f_n\right\|_q\lesssim \varepsilon,\quad \forall \varepsilon>0,
\]
from which we deduce that $a_1C_{\varphi_1}+a_2C_{\varphi_2}+a_3C_{\varphi_3}: A_{\alpha}^p(\mathbb{D})\to A_{\alpha}^q(\mathbb{D})$ is compact. This completes the proof.
\end{proof}

Now Theorem \ref{theorem1.1} follows immediately from Theorems \ref{theorem4.1} and \ref{theorem4.2}.

\subsection{Proof of Theorem 1.2}

We proceed to the proof of Theorem \ref{theorem1.2}, which characterizes the Schatten class membership of $a_1C_{\varphi_1}+a_2C_{\varphi_2}+a_3C_{\varphi_3}$ when $a_1+a_2+a_3=0$. 

%For any $z\in\mathbb{D}$, write $k_z^{[n]}=K_z^{[n]}/\|K_z^{[n]}\|_2$ for the normalized reproducing kernel function in $A_{\alpha}^2(\mathbb{D})$.

\begin{lemma}\label{lemma4.6}
Suppose $N$ is a positive integer with $N>\alpha+2$. Let $r>0$ and $\{\lambda_j\}$ be an $r$-lattice in the Bergman metric, then for any $i\in\mathbb{N}$, $\{f_{\lambda_j,N,2}^{[i]}\}$ is a Bessel sequence in $A_{\alpha}^2(\mathbb{D})$.
\end{lemma}

\begin{proof}
Note that $F_{\lambda_j,N,2}^{[i]}=CK_{\lambda_j,N-2}^{[i]}$. Thus for any $f\in A_{\alpha}^2(\mathbb{D})\subset A_{N-2}^2(\mathbb{D})$, by the reproducing formula, \eqref{equa2.4} and \eqref{equa2.2}, we get
\begin{equation*}
\begin{split}
\big|\langle f,f_{\lambda_j,N,2}^{[i]}\rangle\big|^2&\simeq (1-|\lambda_j|^2)^{2(N+i)-(\alpha+2)}\big|f^{(i)}(\lambda_j)\big|^2\\
&\lesssim (1-|\lambda_j|^2)^{2(N-\alpha-2)}\int_{D(\lambda_j,r)}|f(w)|^2\,{\rm d}A_{\alpha}(w)\lesssim \int_{D(\lambda_j,r)}|f(w)|^2\,{\rm d}A_{\alpha}(w).
\end{split}
\end{equation*}
Recall that there exists a positive integer $N_0$ such that every point in $\mathbb{D}$ belongs to at most $N_0$ of the sets $D(\lambda_j,r)$. Summing over $j$, we get
\begin{equation*}
\sum_{j}\big|\langle f,f_{\lambda_j,N,2}^{[i]}\rangle\big|^2\lesssim \|f\|_2^2.
\end{equation*}
Constant suppressed here depend only on $n$. This means that $\{f_{\lambda_j,N,2}^{[i]}\}$ is a Bessel sequence.
\end{proof}

Let $id: A_{\alpha}^2\to L^2({\rm d}A_{\alpha})$ be the natural embedding isometry. If $T\in \mathcal{S}_{p}(A_{\alpha}^2)$, then $id\cdot T$ and $T$ have the same singular values. Suppose $\varphi$ is a measurable self-map of $\mathbb{D}$, and $\{\lambda_j\}$ is an $r$-lattice in the Bergman metric. Set 
\[
    P_{j}^{\varphi}h=\mathbf{1}_{D_{\varphi}(\lambda_j,2r)}\cdot h,\quad h\in L^2({\rm d}A_{\alpha}).
\]

Then by Lemma \ref{lemma4.6} and Lemma \ref{lemma2.3}, we obtain
\begin{equation}\label{equa4.11}
\sum_{j}\left\|\mathbf{1}_{D_{\varphi}(\lambda_j,2r)}Tf_{\lambda_j,N,2}^{[i]}\right\|_2^p\lesssim \|T\|_{\mathcal{S}_p}^p,\quad i\in\mathbb{N}.
\end{equation}

We are now ready to prove Theorem \ref{theorem1.2}.

\begin{proof}[{\bf Proof of Theorem 1.2}]
{\it Sufficiency}: Denote by $T:=a_1C_{\varphi_1}+a_2C_{\varphi_2}+a_3C_{\varphi_3}$ for simplicity. Choose $r_1>2r>0$ satisfying \eqref{equa2.5}. For any $f\in A_{\alpha}^2(\mathbb{D})$, by \eqref{equa4.5}, we get
\begin{equation}\label{equa4.12}
\langle T^*Tf, f\rangle=\|Tf\|_2^2
\lesssim \int_{\mathbb{D}}|f(z)|^2\cdot \mathcal{M}_{r_1}(\mu_2+\sigma_{2,r})(z)\,{\rm d}A_{\alpha}(z).
\end{equation}
Let ${\rm d}\mu=\mathcal{M}_{r_1}(\mu_2+\sigma_{2,r}){\rm d}A_{\alpha}$. Then \eqref{equa4.12} tells that $T^*T\lesssim T_{\mu}$. By Lemma \ref{lemma2.8}, the assumption in Theorem 1.2 implies that $T_{\mu}\in \mathcal{S}_{\frac{p}{2}}(A_{\alpha}^2)$. It follows that $T^*T\in \mathcal{S}_{\frac{p}{2}}(A_{\alpha}^2)$, and then $T\in \mathcal{S}_p(A_{\alpha}^2)$.

{\it Necessity}: Assume $T=a_1C_{\varphi_1}+a_2C_{\varphi_2}+a_3C_{\varphi_3}\in \mathcal{S}_{p}(A_{\alpha}^2)$ and $p\geq 1$. Given $r>0$, from the proof of Theorem \ref{theorem3.1} and $(a)\Rightarrow (b)$ in Theorem \ref{theorem4.1}, we conclude that
\begin{equation*}
\mathcal{M}_{2r}(\mu_{q}+\sigma_{q,r})(z)\lesssim \sum_{i=0}^{2}\sum_{j=1}^{3}\left\|\mathbf{1}_{D_{\varphi_j}(z,2r)}Tf_{z,N,p}^{[i]}\right\|_q^q,\quad z\in\mathbb{D},\,\, p\leq q.
\end{equation*}
In particular,
\begin{equation}\label{equa4.13}
\mathcal{M}_{2r}(\mu_2+\sigma_{2,r})(z)\lesssim \sum_{i=0}^2\sum_{j=1}^3\left\|\mathbf{1}_{D_{\varphi_j}(z,r)}f_{z,N,2}^{[i]}\right\|_2^2.
\end{equation}
Let $\{\lambda_j\}$ be an $r$-lattice in the Bergman metric. By \eqref{equa4.11} and \eqref{equa4.13}, we obtain
\begin{equation*}
\sum_{j}\big[\mathcal{M}_{2r}(\mu_2+\sigma_{2,r})(\lambda_j)\big]^{\frac{p}{2}}<\infty.
\end{equation*}
Consequently, by \eqref{equa2.2}, we get
\begin{equation*}
\begin{split}
&\quad \int_{\mathbb{D}}\big[\mathcal{M}_r(\mu_2+\sigma_{2,r})(z)\big]^{\frac{p}{2}}{\rm d}\lambda(z)\\
&\leq \sum_{j}\int_{D(\lambda_j,r)}\big[\mathcal{M}_r(\mu_2+\sigma_{2,r})(z)\big]^{\frac{p}{2}}{\rm d}\lambda(z)\lesssim \sum_{j}\big[\mathcal{M}_{2r}(\mu_2+\sigma_{2,r})(\lambda_j)\big]^{\frac{p}{2}}<\infty,
\end{split}
\end{equation*}
i.e. $\mathcal{M}_{r}(\mu_2+\sigma_{2,r})\in L^{\frac{p}{2}}(\mathbb{D},{\rm d}\lambda)$. The proof is complete.
\end{proof}

\begin{remark}\label{remark4.7}
The sufficiency argument in Theorem \ref{theorem1.2} remains valid for all $0<p<\infty$.
\end{remark}

As applications of Theorems \ref{theorem1.1} and \ref{theorem1.2}, we obtain characterizations of the boundedness, compactness and Schatten class membership of differences of two composition operators, thereby recovering the previous results, see for example \cite{CbCkKhPi}, \cite{CbCkKhYj1}, \cite{HxYz} and \cite{KhWm}.

\begin{corollary}\label{corollary4.8}
Let $\alpha>-1$ and $\varphi_1,\varphi_2\in S(\mathbb{D})$. Put 
\[
    \nu_{\varphi_1,\varphi_2,q}=\nu_{\varphi_1,q}^{1,2}+\nu_{\varphi_2,q}^{12}=(\rho_{1,2}^q{\rm d}A_{\alpha})\circ\varphi_1^{-1}+(\rho_{1,2}^{q}{\rm d}A_{\alpha})\circ\varphi_2^{-1}.
\]
Then
\begin{itemize}
\item[(a)] When $0<p,q<\infty$, $C_{\varphi_1}-C_{\varphi_2}: A_{\alpha}^p(\mathbb{D})\to A_{\alpha}^q(\mathbb{D})$ is bounded (compact, resp.) if and only if $\nu_{\varphi_1,\varphi_2,q}$ is a (vanishing, resp.) $(p,q)$-Carleson measure.
\item[(b)] When $1\leq p<\infty$, $C_{\varphi_1}-C_{\varphi_2}\in\mathcal{S}_p(A_{\alpha}^2)$ if and only if $\mathcal{M}_{r}(\mu_{\varphi_1,\varphi_2,2})\in L^{\frac{p}{2}}(\mathbb{D},{\rm d}\lambda)$ for some (or any) $r>0$.
\end{itemize}
\end{corollary}

\begin{proof}
Let $\varphi_3=\varphi_2$ and $(a_1,a_2,a_3)=(1,-\frac{1}{2},-\frac{1}{2})$, then the linear sum $a_1C_{\varphi_1}+a_2C_{\varphi_2}+a_3C_{\varphi_3}$ reduces to the difference $C_{\varphi_1}-C_{\varphi_2}$. In this case, 
\begin{equation*}
\begin{split}
\mu_q&\simeq \big(\rho_{1,2}^{2q}{\rm d}A_{\alpha}\big)\circ\varphi_1^{-1}+\big(\rho_{1,2}^{2q}{\rm d}A_{\alpha}\big)\circ\varphi_2^{-1}\\
&\simeq \left[\rho_{1,2}^q\cdot(1-\chi_{r}){\rm d}A_{\alpha}\right]\circ\varphi_1^{-1}+\left[\rho_{1,2}^q\cdot(1-\chi_{r}){\rm d}A_{\alpha}\right]\circ\varphi_2^{-1},
\end{split}
\end{equation*}
where $\chi_r$ is the characteristic function of the set $\{\beta_{1,2}<r\}$, and by \eqref{equa2.2},
\begin{equation*}
\sigma_{2,r}\simeq \left(\rho_{1,2}^q\cdot\chi_r\,{\rm d}A_{\alpha}\right)\circ\varphi_1^{-1}+\left(\rho_{1,2}^q\cdot\chi_r\,{\rm d}A_{\alpha}\right)\circ\varphi_2^{-1}.
\end{equation*}
Consequently, (a) follows from Theorem \ref{theorem1.1} and (b) follows from Theorem \ref{theorem1.2}, respectively.
\end{proof}

\subsection{Some examples}

We give several explicit examples illustrating that the boundedness and compactness of double differences of composition operators depend on the exponents $p$ and $q$ of the weighted Bergman spaces.

\begin{example}\label{example4.3}
Let $\varphi_1(z)=z$, $\varphi_2(z)=z/2$ and $\varphi_3(z)=0$. Set 
\[
    T:=(C_{\varphi_1}-C_{\varphi_2})-(C_{\varphi_2}-C_{\varphi_3})=C_{\varphi_1}-2C_{\varphi_2}+C_{\varphi_3},
\]
then the following assertions hold:
\begin{itemize}
\item[(a)] If $p<q$, then $T: A_{\alpha}^p(\mathbb{D})\to A_{\alpha}^q(\mathbb{D})$ is not bounded;
\item[(b)] If $p=q$, then $T: A_{\alpha}^p(\mathbb{D})\to A_{\alpha}^q(\mathbb{D})$ is bounded but not compact;
\item[(c)] If $p>q$, then $T: A_{\alpha}^p(\mathbb{D})\to A_{\alpha}^q(\mathbb{D})$ is compact. 
\end{itemize}
\end{example}

\begin{proof}
First, we observe that $T(1)=T(z)=0$, while, for $n\geq 2$, 
\[
    T(z^n)=(1-2^{1-n})z^n,
\]
Recalling the standard norm estimate $\|z^n\|_p\simeq n^{-(\alpha+1)/p}$, we get
\begin{equation}\label{equa4.10}
\frac{\|Tz^n\|_q}{\|z^n\|_p}\simeq (1-2^{1-n})\,n^{(\alpha+1)(\frac{1}{p}-\frac{1}{q})}.
\end{equation}
Now we proceed by cases:

(a) If $p<q$, then the right-hand side of \eqref{equa4.10} tends to $\infty$. Thus $T$ is unbounded.

(b) If $p=q$, the boundedness of $C_{\varphi_1}$, $C_{\varphi_2}$ and $C_{\varphi_3}$ on $A_{\alpha}^p(\mathbb{D})$ implies that $T$ is bounded. Consider the normalized monomials $g_n=z^n/\|z^n\|_p$. Clearly, $g_n$ converges weakly to $0$ in $A_{\alpha}^p(\mathbb{D})$, while by \eqref{equa4.10}, we have
\[
    \|Tg_n\|_p\simeq 1-2^{1-n}\to 1.
\]
Hence $T$ is not compact.

(c) If $p>q$, then $C_{\varphi_1}$, $C_{\varphi_2}$ and $C_{\varphi_3}$ are compact from $A_{\alpha}^p(\mathbb{D})$ to $A_{\alpha}^q(\mathbb{D})$. Thus $T$ is compact.
\end{proof}

\begin{example}\label{example4.4}
Let $\kappa(z)=\frac{1+z}{1-z}$, which maps the unit disk $\mathbb{D}$ conformally onto the right half-plane $\mathbb{H}=\big\{w: \Re w>0\big\}$. Put $U(z)=\sqrt{\kappa(z)}$ and let 
\[
    \varphi_j(z)=\kappa^{-1}(U(z)+j),\quad j=1,2,3.
\]
Then the following assertions hold:
\begin{itemize}
\item[(a)] $C_{\varphi_1}-C_{\varphi_2}$ and $C_{\varphi_2}-C_{\varphi_3}$ are bounded but noncompact from $A^1(\mathbb{D})$ to $A^4(\mathbb{D})$;
\item[(b)] $C_{\varphi_1}-2C_{\varphi_2}+C_{\varphi_3}: A^1(\mathbb{D})\to A^4(\mathbb{D})$ is compact.
\end{itemize}
\end{example}

\begin{proof}
Let $\Sigma=\left\{\xi\in \mathbb{H}: |{\rm arg}\,\xi|<\pi/4 \right\}$. Then the map $\xi=U(z)$ is conformal from $\mathbb{D}$ onto $\Sigma$, with $z=\kappa^{-1}(\xi^2)=\frac{\xi^2-1}{\xi^2+1}$, and 
\begin{equation}\label{equa4.011}
\left|\frac{{\rm d}z}{{\rm d}\xi}\right|=\frac{|4\xi|}{|\xi^2+1|^2}\simeq \frac{1}{(\Re\xi)^3},
\end{equation}
Since $|\xi|\simeq \Re \xi$ on $\Sigma$.

On the other hand, since the pseudo-hyperbolic metric is invariant under $\kappa$, we get
\begin{equation}\label{equa4.012}
\begin{split}
\rho_{i,j}(z)&=\rho_{\mathbb{H}}\big(\kappa(\varphi_i(z)),\kappa(\varphi_j(z))\big)=\left|\frac{(U(z)+i)-(U(z)+j)}{(U(z)+i)+(\overline{U(z)+j})}\right|\\
&=\frac{|i-j|}{2\Re U(z)+i+j}\simeq \frac{1}{\Re U(z)},\quad i\neq j.
\end{split}
\end{equation}

Note that $\overline{\varphi_j(\mathbb{D})}\cap \partial\mathbb{D}=\{1\}$. Given $r>0$, choose $a\in \mathbb{D}$ sufficiently close to 1 such that $D(a,r)\cap \varphi_j(\mathbb{D})\neq \emptyset$. Let $D_{\mathbb{H}}(\kappa(a),r)$ denote the corresponding Bergman disk in the right half-plane, and set
\[
    \Omega_{a,j}=\big\{\xi\in\Sigma: \xi+j\in D_{\mathbb{H}}(\kappa(a),r)\big\},\quad j=1,2, 3.
\]
Then 
$$\varphi_j^{-1}(D(a,r))=\big\{\kappa^{-1}(\xi^2): \xi\in \Omega_{a,j}\big\}.$$ 
Therefore, by \eqref{equa4.011} and \eqref{equa4.012}, we get
\begin{equation}\label{equa4.013}
\begin{split}
\nu_{\varphi_1,q}^{1,2}(D(a,r))&=\nu_{\varphi_1,4}^{1,2}(D(a,r))=\int_{\varphi_1^{-1}(D(a,r))}\rho_{1,2}^4(z)\,{\rm d}A(z)\\
&\simeq \int_{\Omega_{a,1}}\frac{1}{(\Re \xi)^{10}}\,{\rm d}A(\xi).
\end{split}
\end{equation}
From \cite{CbKhSw}, we know that $\Re \xi\simeq \Re\kappa(a)$ if $\xi\in D_{\mathbb{H}}(\kappa(a),r)$, and $A\big(D_{\mathbb{H}}(\kappa(a),r)\big)\simeq (\Re\kappa(a))^2$. Moreover, a direct calculation gives that
\[
    1-|a|^2=\frac{4\Re\kappa(a)}{|\kappa(a)+1|^2}\simeq \frac{1}{\Re\kappa(a)}.
\]
Therefore, by \eqref{equa4.013}, we get
\begin{equation*}
\begin{split}
\nu_{\varphi_1,4}^{1,2}(D(a,r))&\lesssim \frac{1}{(\Re\kappa(a))^{10}}\int_{D_{\mathbb{H}}(\kappa(a),r)}{\rm d}A(\xi)\simeq \frac{1}{\Re\kappa(a)^{8}}\simeq (1-|a|^2)^8.
\end{split}
\end{equation*}
It follows that
\[
    \frac{\nu_{\varphi_1,q}^{1,2}(D(a,r))}{(1-|a|^2)^{2q/p}}=\frac{\nu_{\varphi_1,4}^{1,2}(D(a,r))}{(1-|a|^2)^8}\lesssim 1
\]
for any $a\in\mathbb{D}$ sufficiently close to 1, with $D(a,r)\cap \varphi_1(\mathbb{D})\neq \emptyset$. This means that $\nu_{\varphi_1,4}^{1,2}$ is a $(1,4)$-Carleson measure. Similarly, $\nu_{\varphi_2,4}^{1,2}$ is also a $(1,4)$-Carleson measure. By Corollary \ref{corollary4.8}, $C_{\varphi_1}-C_{\varphi_2}: A^1(\mathbb{D})\to A^4(\mathbb{D})$ is bounded. Similarly, $C_{\varphi_2}-C_{\varphi_3}: A^1(\mathbb{D})\to A^4(\mathbb{D})$ is also bounded.

Choose $0<r_0<\frac{1}{2}\log(1+\sqrt{2})$ and $s_0=\tanh(r_0)<\sqrt{2}-1$. Let $a_{\xi}=\kappa^{-1}(\xi+1)$ for $\xi\in \mathbb{R}^+$. Note that the Bergman disk $D_{\mathbb{H}}(\kappa(a_{\xi}),r_0)$ in $\mathbb{H}$ is also an Euclidean disk with center $C_{\xi}=(\xi+1)\frac{1+s_0^2}{1-s_0^2}$ and radius $R_{\xi}=(\xi+1)\frac{2s_0}{1-s_0^2}$. By the choice of $r_0$, we get $1+s_0^2>2\sqrt{2}s_0$, and then
\[
    \lim\limits_{\xi\to+\infty}\sqrt{2}R_{\xi}-(C_{\xi}-1)<0.
\]
It follows that 
\[
    D_{\mathbb{H}}(\kappa(a_{\xi}),r_0)\subset 1+\Sigma.
\]
for sufficiently large $\xi$. Therefore,
\begin{equation*}
\begin{split}
\nu_{\varphi_1,4}^{1,2}(D(a_{\xi},r_0))&=\int_{\varphi_1^{-1}\big(D(a_{\xi}),r_0\big)}\rho_{1,2}^4(z)\,{\rm d}A(z)\\
&\simeq \int_{D_{\mathbb{H}}(\kappa(a_{\xi}),r_0)}\frac{1}{(\Re w)^{10}}{\rm d}A(w)\simeq \frac{1}{(\Re\kappa(a_{\xi}))^8}\simeq (1-|a_{\xi}|^2)^8.
\end{split}
\end{equation*}
This means that $\nu_{\varphi_1,4}^{1,2}$ is not vanishing $(1,4)$-Carleson. By Corollary \ref{corollary4.8}, $C_{\varphi_1}-C_{\varphi_2}$ is not compact from $A^1(\mathbb{D})$ to $A^4(\mathbb{D})$. Similarly, $C_{\varphi_2}-C_{\varphi_3}: A^1(\mathbb{D})\to A^4(\mathbb{D})$ is also non-compact.

Now we proceed to the proof of $(b)$. For $a\in\mathbb{D}$ sufficently close to 1 satisfying $\varphi_1(\mathbb{D})\cap D(a,r)\neq \emptyset$, a similar discussion as above yields that
\begin{equation*}
\begin{split}
\mu_{\varphi_1,4}(D(a,r))&=\int_{\varphi_1^{-1}(D(a,r))}\big[\rho_{1,2}^8(z)+\rho_{1,3}^{8}(z)\big]\,{\rm d}A(z)\\
&\simeq \int_{\Omega_{a,1}}\frac{1}{(\Re\xi)^{14}}{\rm d}A(\xi)\lesssim \int_{D_{\mathbb{H}}(\kappa(a),r)}\frac{1}{(\Re\xi)^{14}}\,{\rm d}A(\xi)\\
&\simeq \frac{1}{(\Re\kappa(a))^{12}}\simeq (1-|a|^2)^{12}.
\end{split}
\end{equation*}
Therefore,
\begin{equation*}
\frac{\mu_{\varphi_1,q}(D(a,r))}{(1-|a|^2)^{2q/p}}=\frac{\mu_{\varphi_1,r}(D(a,r))}{(1-|a|^2)^8}\lesssim (1-|a|^2)^4\to 0
\end{equation*}
as $|a|\to 1^-$. This means that $\mu_{\varphi_1,4}$ is a vanishing  $(1,4)$-Carleson measure. Similarly, $\mu_{\varphi_2,4}$ and $\mu_{\varphi_3,4}$ are also vanishing $(1,4)$-Carleson measures. 
On the other hand, a direct calculation gives that
\begin{equation*}
|\varphi_1(z)-2\varphi_2(z)+\varphi_3(z)|=\frac{4}{|(U(z)+2)(U(z)+3)(U(z)+4)|}\simeq \frac{1}{(\Re U(z))^3},
\end{equation*}
and 
\begin{equation*}
1-|\varphi_j(z)|^2=\frac{4\Re[U(z)+j]}{|U(z)+j+1|^2}\simeq \frac{1}{\Re U(z)}.
\end{equation*}
It follows that
\begin{equation*}
\begin{split}
\sigma_{\varphi_1,4,r}(D(a,r))&=\int_{\varphi_1^{-1}(D(a,r))}\frac{|\varphi_1(z)-2\varphi_2(z)+\varphi_3(z)|^4}{(1-|\varphi_1(z)|^2)^4}\chi_{1,r}(z)\,{\rm d}A(z)\\
&\lesssim \int_{\varphi_1^{-1}(D(a,r))}\frac{1}{(\Re U(z))^8}\,{\rm d}A(z)\\
&\lesssim \int_{D_{\mathbb{H}}(\kappa(a),r)}\frac{1}{(\Re\xi)^{14}}{\rm d}A(\xi)\simeq \frac{1}{(\Re\kappa(a))^{12}}\simeq (1-|a|^2)^{12}.
\end{split}
\end{equation*}
Then $\frac{\sigma_{\varphi_1,4,r}(D(a,r))}{(1-|a|^2)^{8}}\to 0$ as $|a|\to 1^-$. This means that $\sigma_{\varphi_1,4,r}$ is a vanishing $(1,4)$-Carleson measure. By Theorem \ref{theorem4.1}, $C_{\varphi_1}-2C_{\varphi_2}+C_{\varphi_3}$ is compact from $A^1(\mathbb{D})$ to $A^4(\mathbb{D})$.
\end{proof}

\begin{example}\label{example4.5}
Put $V(z)=\kappa(z)^{2/3}$ and let
\[
    \varphi_j(z)=\kappa^{-1}(V(z)+j),\quad j=1,2,3.
\]
Then the following assertions hold:
\begin{itemize}
\item[(a)] $C_{\varphi_1}-C_{\varphi_2}$ and $C_{\varphi_2}-C_{\varphi_3}$ are unbounded from $A^1(\mathbb{D})$ to $A^4(\mathbb{D})$;
\item[(b)] $C_{\varphi_1}-2C_{\varphi_2}+C_{\varphi_3}: A^1(\mathbb{D})\to A^4(\mathbb{D})$ is compact.
\end{itemize}
\end{example}

\begin{proof}
The proof is similar to that in Example 4.7, and we provide the details for completeness.

Write $\eta=V(z)$ and $\Sigma_{2/3}=\big\{\eta: |{\rm arg}\,\eta|<\pi/3\big\}$. Then $\Re \eta\simeq |\eta|$ on $\Sigma_{2/3}$ and 
\[
    z=\kappa^{-1}(\eta^{3/2})=\frac{\eta^{3/2}-1}{\eta^{3/2}+1},\quad \left|\frac{{\rm d}z}{{\rm d}\eta}\right|=\frac{3|\eta|^{1/2}}{|1+\eta^{3/2}|^2}\simeq \frac{1}{(\Re \eta)^{5/2}}.
\]
As in Example 4.7, for $i\neq j$,
\[
    \rho_{i,j}(z)\simeq \frac{1}{\Re V(z)},\quad 1-|\varphi_j(z)|^2\simeq \frac{1}{{\Re V(z)}}.
\]

Choose $r_0>0$ sufficiently small and take $a_{\eta}=\kappa^{-1}(\eta+1)$ for $\eta\in\mathbb{R}^+$. The same disk-geometry shows that $D_{\mathbb{H}}(\eta,r_0)\subset 1+\Sigma_{2/3}$ for large $\eta$. Consequently,
\begin{equation*}
\begin{split}
\nu_{\varphi_1,4}^{1,2}(D(a_{\eta},r_0))&\simeq \int_{D_{\mathbb{H}}(\eta+1,r_0)}\frac{1}{(\Re w)^4}\cdot \frac{1}{(\Re w)^5}\,{\rm d}A(w)\\
&\simeq \frac{1}{(\Re \kappa(a_\eta))^7}\simeq (1-|a_{\eta}|^2)^7.
\end{split}
\end{equation*}
And then
\begin{equation*}
\frac{\nu_{\varphi_1,4}^{1,2}(D(a_{\eta},r_0))}{(1-|a_{\eta}|^2)^{8}}\simeq \frac{1}{1-|a_{\eta}|^2}\to \infty
\end{equation*}
as $\eta\to +\infty$, or equivalently as $a_{\eta}\to 1$. This means that $\nu_{\varphi_1,4}^{1,2}$ is not $(1,4)$-Carleson, so $C_{\varphi_1}-C_{\varphi_2}: A^1(\mathbb{D})\to A^4(\mathbb{D})$ is unbounded. Similarly, $C_{\varphi_2}-C_{\varphi_3}$ is also unbounded from $A^1(\mathbb{D})$ to $A^4(\mathbb{D})$. 

For $a\in\mathbb{D}$ sufficiently close to $1$ such that $\varphi_1(\mathbb{D})\cap D(a,r)\neq \emptyset$, as in the proof of Example 4.7, we get
\begin{equation*}
\begin{split}
\mu_{\varphi_1,4}(D(a,r))&=\int_{\varphi_1^{-1}(D(a,r))}\left[\rho_{1,2}^8(z)+\rho_{1,3}^8(z)\right]\,{\rm d}A(z)\\
&\lesssim \int_{D_{\mathbb{H}}(\kappa(a),r)}\frac{1}{(\Re \eta)^8}\cdot \frac{1}{(\Re \eta)^5}{\rm d}A(\eta)\\
&\simeq \frac{1}{(\Re \kappa(a))^{11}}\simeq (1-|a|^2)^{11}.
\end{split}
\end{equation*}
Consequently, $\frac{\mu_{\varphi_1,4}(D(a,r))}{(1-|a|^2)^8}\lesssim (1-|a|^2)^3\to 0$. This means that $\mu_{\varphi_1,4}$ is a vanishing $(1,4)$-Carleson measure. Similarly, $\mu_{\varphi_2,4}$ and $\mu_{\varphi_3,4}$ are also vanishing $(p,q)$-Carleson measures.

Furthermore, the identity
\[
    \varphi_1(z)-2\varphi_2(z)+\varphi_3(z)=\frac{4}{(V(z)+2)(V(z)+3)(V(z)+4)}
\]
gives that 
$$\frac{|\varphi_1-2\varphi_2+\varphi_3|}{1-|\varphi_1|^2}\simeq \frac{1}{(\Re V)^2}.$$ 
Therefore,
\begin{equation*}
\sigma_{\varphi_1,4,r}(D(a,r))\lesssim \int_{D_{\mathbb{H}}(\kappa(a,r))}\frac{1}{(\Re \eta)^8}\cdot \frac{1}{(\Re \eta)^5}\,{\rm d}A(\eta)\lesssim \frac{1}{(\Re\kappa(a))^{11}}\simeq (1-|a|^2)^{11}.
\end{equation*}
Then $\frac{\sigma_{\varphi_1,4,r}(D(a,r))}{(1-|a|^2)^8}\to 0$, which shows that $\sigma_{\varphi_1,4,r}$ is a vanishing $(1,4)$-Carleson measure. By Theorem \ref{theorem4.1}, $C_{\varphi_1}-2C_{\varphi_2}+C_{\varphi_3}: A^1(\mathbb{D})\to A^4(\mathbb{D})$ is compact.
\end{proof}

\section{Proof of Theorems 1.3 and 1.4}

In this section, we prove Theorems \ref{theorem1.3} and \ref{theorem1.4}. We first characterize the boundedness and compactness of $C_{\varphi_1}-C_{\varphi_2}-C_{\varphi_3}$ between weighted Bergman spaces, and then establish its Schatten class characterization on $A_{\alpha}^2$.

We first consider the case $0<p\leq q<\infty$ in Theorem \ref{theorem1.3}.

\begin{proof}[{\bf Proof of Theorem 1.3 (1) }] 
{\it Necessity}: Assume $C_{\varphi_1}-C_{\varphi_2}-C_{\varphi_3}: A_{\alpha}^p(\mathbb{D})\to A_{\alpha}^q(\mathbb{D})$ is bounded. Theorem \ref{theorem3.1}, applied to the coefficients $(1,-1,-1)$ gives that $\omega_{\varphi_1,q}$, $\omega_{\varphi_2,q}$ and $\mu_{\varphi_2,q}^{2,1}$ are $(p,q)$-Carleson measures. Then by Lemma \ref{lemma2.7}, we get
\begin{equation}\label{equa5.1}
\sup_{z\in\mathbb{D}}\frac{\int_{D_{\varphi_2}(z,r)}\rho_{1,2}^q(w)\left[\rho_{1,2}^q(w)+\rho_{2,3}^q(w)\right]\,{\rm d}A_{\alpha}(w)}{(1-|z|^2)^{q(2+\alpha)/p}}<\infty.
\end{equation}
Recall that $G_{2,r}=\{z:\,\beta_{2,1}(z)<r,\,\beta_{2,3}(z)<r\}$. So by \eqref{equa5.1}, we get
\begin{equation}\label{equa5.2}
\sup_{z\in\mathbb{D}}\frac{\int_{D_{\varphi_2}(z,r)\backslash G_{2,r}}\rho_{1,2}^q(w)\,{\rm d}A_{\alpha}(w)}{(1-|z|^2)^{q(2+\alpha)/p}}<\infty.
\end{equation}
Then combining \eqref{equa3.5}, \eqref{equa3.8}, \eqref{equa3.9} and \eqref{equa3.10}, we get
\begin{equation*}
\sup_{z\in\mathbb{D}}\frac{\int_{D_{\varphi_1}(z,r)}\left|\frac{\varphi_2(w)-\varphi_1(w)}{1-\overline{z}\varphi_3(w)}\big[Q_z^{1,2}(w)\big]^{N+1}\right|^q\,{\rm d}A_{\alpha}(w)}{(1-|z|^2)^{q(2+\alpha)/p}}<\infty.
\end{equation*}
Similarly, by rewriting the linear sum as $-C_{\varphi_2}+C_{\varphi_1}-C_{\varphi_3}$ and interchanging the roles of $\varphi_1$ and $\varphi_2$, we obtain
\begin{equation}\label{equa5.3}
\sup_{z\in\mathbb{D}}\frac{\int_{D_{\varphi_2}(z,r)}\left|\frac{\varphi_1(w)-\varphi_2(w)}{1-\overline{z}\varphi_3(w)}\big[Q_{z}^{2,1}(w)\big]^{N+1}\right|^q\,{\rm d}A_{\alpha}(w)}{(1-|z|^2)^{q(2+\alpha)/p}}<\infty.
\end{equation}
When $w\in D_{\varphi_2}(z,r)\cap G_{2,r}$, by \eqref{equa2.2} and \eqref{equa2.3}, we have
\begin{equation*}
\left|\frac{\varphi_1(w)-\varphi_2(w)}{1-\overline{z}\varphi_3(w)}\right|\big|Q_z^{2,1}(w)\big|^{N+1}\simeq \rho_{1,2}(w).
\end{equation*}
So by \eqref{equa5.3}, we get
\begin{equation*}
\sup_{z\in\mathbb{D}}\frac{\int_{D_{\varphi_2}(z,r)\cap G_{2,r}}\rho_{1,2}^q(w)\,{\rm d}A_{\alpha}(w)}{(1-|z|^2)^{q(2+\alpha)/p}}<\infty.
\end{equation*}
This, together with \eqref{equa5.2}, shows that
\begin{equation}\label{equa5.4}
\sup_{z\in\mathbb{D}}\frac{\int_{D_{\varphi_2}(z,r)}\rho_{1,2}^q(w)\,{\rm d}A_{\alpha}(w)}{(1-|z|^2)^{q(2+\alpha)/p}}<\infty.
\end{equation}
Then by Lemma \ref{lemma2.7}, $\nu_{\varphi_2,q}^{2,1}=(\rho_{2,1}^q{\rm d}A_{\alpha})\circ\varphi_2^{-1}$ is a $(p,q)$-Carleson measure. Similarly, $\nu_{\varphi_3,q}^{3,1}$ is also a $(p,q)$-Carleson measure.

On the other hand, by \eqref{equa3.2}, we have
\begin{equation*}
\sup_{z\in\mathbb{D}}\frac{\int_{D_{\varphi_1}(z,r)}\left|1-\big[Q_z^{1,2}(w)\big]^N-\big[Q_z^{1,3}(w)\big]^N\right|^q\,{\rm d}A_{\alpha}(w)}{(1-|z|^2)^{q(2+\alpha)/p}}<\infty.
\end{equation*}
Similarly, rewriting the sum as $-C_{\varphi_2}+C_{\varphi_1}-C_{\varphi_3}$ again, we get
\begin{equation}\label{equa5.5}
\sup_{z\in\mathbb{D}}\frac{\int_{D_{\varphi_2}(z,r)}\left|1-\big[Q_z^{2,1}(w)\big]^N+\big[Q_z^{2,3}(w)\big]^N\right|^q\,{\rm d}A_{\alpha}(w)}{(1-|z|^2)^{q(2+\alpha)/p}}<\infty.
\end{equation}
Since $\left|1-[Q_{z}^{2,1}(w)]^N\right|\lesssim \rho_{1,2}(w)$ if $w\in D_{\varphi_2}(z,r)$ and $|Q_z^{2,3}(w)|\simeq 1$ if $w\in B_r^{2,3}$, it follows from \eqref{equa5.4} and \eqref{equa5.5} that
\begin{equation*}
\sup_{z\in\mathbb{D}}\frac{\int_{D_{\varphi_2}(z,r)}\chi_{B_r^{2,3}}(w){\rm d}A_{\alpha}(w)}{(1-|z|^2)^{q(2+\alpha)/p}}<\infty.
\end{equation*}
This shows that $\tau_{\varphi_2,r}^{2,3}$ is a $(p,q)$-Carleson measure. Similarly, $\tau_{\varphi_3,r}^{2,3}$ is also a $(p,q)$-Carleson measure.

Now we assume $C_{\varphi_1}-C_{\varphi_2}-C_{\varphi_3}: A_{\alpha}^p(\mathbb{D})\to A_{\alpha}^q(\mathbb{D})$ is compact, then by Lemma \ref{lemma2.5},
\begin{equation*}
\lim\limits_{|z|\to 1^-}\big\|(a_{1}C_{\varphi_1}-a_2C_{\varphi_2}-a_3C_{\varphi_3})f_{z,N,p}^{[k]}\big\|_q=0,\quad k\in\mathbb{N}.
\end{equation*}
And by Theorem \ref{theorem3.1}, $\omega_{\varphi_1,q}$, $\omega_{\varphi_2,q}$ and $\mu_{\varphi_2,q}^{2,1}$ are all vanishing $(p,q)$-Carleson measures. Then modifying the proof of the boundedness part, replacing ``$\sup\limits_{z\in\mathbb{D}}$'' by ``$\lim\limits_{|z|\to 1^-}$'', and replacing ``$<\infty$'' by ``$=0$'' in the corresponding process, we conclude that $\nu_{\varphi_2,q}^{2,1}$, $\nu_{\varphi_3,q}^{3,1}$, $\tau_{\varphi_2,r}^{2,3}$ and $\tau_{\varphi_3,r}^{2,3}$ are all vanishing $(p,q)$-Carleson measures.

{\it Sufficiency}: Given $r>0$, assume $\omega_{\varphi_1,q}$, $\nu_{\varphi_2,q}^{2,1}$, $\nu_{\varphi_3,q}^{3,1}$, $\tau_{\varphi_2,r}^{2,3}$ and $\tau_{\varphi_3,r}^{2,3}$ are all $(p,q)$-Carleson measures. Let $r_0=r/2$. For any $f\in A_{\alpha}^p(\mathbb{D})$, we write
\begin{equation*}
\begin{split}
&\quad \big\|(C_{\varphi_1}-C_{\varphi_2}-C_{\varphi_3})f\big\|_q^q\\
&=\Bigg(\int_{G_{1,r_0}}+\int_{E_{1,r_0}}+\int_{K_{1,r_0}^{1,2}}+\int_{K_{1,r_0}^{1,3}}\Bigg)\left|(C_{\varphi_1}-C_{\varphi_2}-C_{\varphi_3})f(z)\right|^q\,{\rm d}A_{\alpha}(z).
\end{split}
\end{equation*}
Now we estimate each part of the above integral separately.

For $z\in G_{1,r_0}$, by Lemma \ref{lemma2.1}, we have
\begin{equation*}
\big|f(\varphi_1(z))-f(\varphi_2(z))\big|^q\lesssim \frac{\rho_{1,2}^q(z)}{(1-|\varphi_2(z)|^2)^{2+\alpha}}\int_{D(\varphi_2(z),r)}|f(w)|^q\,{\rm d}A_{\alpha}(w),
\end{equation*}
and 
\begin{equation*}
\big|f(\varphi_1(z))-f(\varphi_3(z))\big|^q\lesssim \frac{\rho_{1,3}^q(z)}{(1-|\varphi_3(z)|^2)^{2+\alpha}}\int_{D(\varphi_3(z),r)}|f(w)|^q\,{\rm d}A_{\alpha}(w).
\end{equation*}
Since $G_{1,r_0}\subset B_{r}^{2,3}$, we use Fubini's Theorem, \eqref{equa2.2} and \eqref{equa2.4} to obtain
\begin{equation}\label{equa5.6}
\begin{split}
&\quad \int_{G_{1,r_0}}\left|(C_{\varphi_1}-C_{\varphi_2}-C_{\varphi_3})f(z)\right|^q\,{\rm d}A_{\alpha}(z)\\
&\lesssim \int_{\mathbb{D}}\Bigg(\frac{\rho_{1,2}^q(z)}{(1-|\varphi_2(z)|^2)^{2+\alpha}}\int_{D(\varphi_2(z),r)}|f(w)|^q\,{\rm d}A_{\alpha}(w)\Bigg){\rm d}A_{\alpha}(z)\\
&\quad\quad +\int_{\mathbb{D}}\Bigg(\frac{\rho_{1,3}^q(z)}{(1-|\varphi_3(z)|^2)^{2+\alpha}}\int_{D(\varphi_3(z),r)}|f(w)|^q{\rm d}A_{\alpha}(w)\Bigg)\,{\rm d}A_{\alpha}(z)\\
&\quad\quad +\int_{\mathbb{D}}\chi_{B_r^{2,3}}(z)\Big[|f(\varphi_2(z))|^q+|f(\varphi_3(z))|^q\Big]\,{\rm d}A_{\alpha}(z)\\
&\lesssim \int_{\mathbb{D}}|f(w)|^q\Bigg(\frac{\int_{D_{\varphi_2}(w,r)}\rho_{1,2}^q(z)\,{\rm d}A_{\alpha}(z)+\int_{D_{\varphi_3}(w,r)}\rho_{1,3}^q(z)\,{\rm d}A_{\alpha}(z)}{(1-|w|^2)^{2+\alpha}}\Bigg){\rm d}A_{\alpha}(w)\\
&\quad \quad +\int_{\mathbb{D}}|f(w)|^q\Bigg(\frac{\int_{D_{\varphi_2}(w,r)\cup D_{\varphi_3}(w,r)}\chi_{B_r^{2,3}}(z)\,{\rm d}A_{\alpha}(z)}{(1-|w|^2)^{2+\alpha}}\Bigg){\rm d}A_{\alpha}(w)\\
&=\int_{\mathbb{D}}|f(w)|^q\cdot \mathcal{M}_{r}(\nu_{\varphi_2,q}^{2,1}+\nu_{\varphi_3,q}^{3,1}+\tau_{\varphi_2,r}^{2,3}+\tau_{\varphi_3,r}^{2,3})(w)\,{\rm d}A_{\alpha}(w).
\end{split}
\end{equation}
Note that $\rho_{1,2}\geq \tanh(r_0)$ and $\rho_{1,3}\geq \tanh(r_0)$ on the set $E_{1,r_0}$. So again by \eqref{equa2.4}, \eqref{equa2.2} and Fubini's Theorem, we obtain
\begin{equation}\label{equa5.7}
\begin{split}
&\quad \int_{E_{1,r_0}}\left|(C_{\varphi_1}-C_{\varphi_2}-C_{\varphi_3})f(z)\right|^q\,{\rm d}A_{\alpha}(z)\\
&\lesssim \int_{E_{1,r_0}}\Big[\rho_{1,2}^q\,\rho_{1,3}^q|f(\varphi_1(z))|^q+\rho_{1,2}^q|f(\varphi_2(z))|^q+\rho_{1,3}^q|f(\varphi_3(z))|^q\Big]\,{\rm d}A_{\alpha}(z)\\
&\lesssim \int_{\mathbb{D}}|f(w)|^q\cdot \mathcal{M}_r(\omega_{\varphi_1,q}+\nu_{\varphi_2,q}^{2,1}+\nu_{\varphi_3,q}^{3,1})(w)\,{\rm d}A_{\alpha}(w).
\end{split}
\end{equation}

Next we estimate the integral over $K_{1,r_0}^{1,2}$ and $K_{1,r_0}^{1,3}$. Using Lemma \ref{lemma2.1}, Fubini's Theorem, \eqref{equa2.2} and \eqref{equa2.4}, we obtain
\begin{equation}\label{equa5.8}
\begin{split}
&\quad \int_{K_{1,r_0}^{1,2}}\left|(C_{\varphi_1}-C_{\varphi_2}-C_{\varphi_3})f(z)\right|^q\,{\rm d}A_{\alpha}(z)\\
&\lesssim \int_{K_{1,r_0}^{1,2}}\Bigg(\frac{\rho_{1,3}^q(z)}{(1-|\varphi_3(z)|^2)^{2+\alpha}}\int_{D(\varphi_3(z),r)}|f(w)|^q\,{\rm d}A_{\alpha}(w)\Bigg)\,{\rm d}A_{\alpha}(z)\\
&\quad \quad +\int_{K_{1,r_0}^{1,2}}\rho_{1,2}^q(z)\,|f(\varphi_2(z))|^q\,{\rm d}A_{\alpha}(z)\\
&\lesssim \int_{\mathbb{D}}|f(w)|^q\cdot\mathcal{M}_r(\nu_{\varphi_3,q}^{3,1}+\nu_{\varphi_2,q}^{2,1})(w)\,{\rm d}A_{\alpha}(w).
\end{split}
\end{equation}
Similarly, 
\begin{equation}\label{equa5.9}
\int_{K_{1,r_0}^{1,3}}\left|(C_{\varphi_1}-C_{\varphi_2}-C_{\varphi_3})f(z)\right|^q\,{\rm d}A_{\alpha}(z)\lesssim \int_{\mathbb{D}}|f(w)|^q\cdot \mathcal{M}_r(\nu_{\varphi_2,q}^{2,1}+\nu_{\varphi_3,q}^{3,1})(w)\,{\rm d}A_{\alpha}(w).
\end{equation}

For simplicity, set
\[
    \mathbf{M}_{r}(z)=\mathcal{M}_r(\omega_{\varphi_1,q}+\nu_{\varphi_2,q}^{2,1}+\nu_{\varphi_3,q}^{3,1}+\tau_{\varphi_2,r}^{2,3}+\tau_{\varphi_3,r}^{2,3})(z),
\]
and 
\[
    \mathbf{M}_{r,\frac{q}{p}}(z)=\mathcal{M}_{r,\frac{q}{p}}(\omega_{\varphi_1,q}+\nu_{\varphi_2,q}^{2,1}+\nu_{\varphi_3,q}^{3,1}+\tau_{\varphi_2,r}^{2,3}+\tau_{\varphi_3,r}^{2,3})(z).
\]
Putting \eqref{equa5.6}-\eqref{equa5.9} together, and using \eqref{equa2.4}, we conclude that
\begin{equation}\label{equa5.10}
\begin{split}
\big\|(C_{\varphi_1}-C_{\varphi_2}-C_{\varphi_3})f\big\|_q^q&\lesssim \int_{\mathbb{D}}|f(z)|^q\cdot \mathbf{M}_{r}(z)\,{\rm d}A_{\alpha}(z)\\
&\lesssim \|f\|_p^{q-p}\cdot \int_{\mathbb{D}}|f(z)|^p\cdot \mathbf{M}_{r,\frac{q}{p}}(z)\,{\rm d}A_{\alpha}(z)\\
&\leq \|f\|_p^q\cdot \sup_{z\in\mathbb{D}}\mathbf{M}_{r,\frac{q}{p}}(z).
\end{split}
\end{equation}
Thus, the fact that $\omega_{\varphi_1,q}$, $\nu_{\varphi_2,q}^{2,1}$, $\nu_{\varphi_3,q}^{3,1}$, $\tau_{\varphi_2,r}^{2,3}$ and $\tau_{\varphi_3,r}^{2,3}$ are $(p,q)$-Carleson measures implies the boundedness of $C_{\varphi_1}-C_{\varphi_2}-C_{\varphi_3}$ from $A_{\alpha}^p(\mathbb{D})$ to $A_{\alpha}^q(\mathbb{D})$.

Now we assume that $\omega_{\varphi_1,q}$, $\nu_{\varphi_2,q}^{2,1}$, $\nu_{\varphi_3,q}^{3,1}$, $\tau_{\varphi_2,r}^{2,3}$ and $\tau_{\varphi_3,r}^{2,3}$ are all vanishing $(p,q)$-Carleson measures. By Lemma \ref{lemma2.7}, for any $\varepsilon>0$, we can choose $\delta\in (0,1)$ such that $\mathbf{M}_{r,\frac{q}{p}}(z)<\varepsilon$ whenever $|z|>\delta$. Let $\{f_n\}$ be any bounded sequence in $A_{\alpha}^p(\mathbb{D})$ that converges to 0 uniformly on compact subset of $\mathbb{D}$. Then by \eqref{equa5.10}, we have
\begin{align*}
\big\|(C_{\varphi_1}-C_{\varphi_2}-C_{\varphi_3})f_n\big\|_q^q\lesssim \Bigg(\int_{|z|\leq \delta}+\int_{|z|>\delta}\Bigg)\,|f_n(z)|^p\cdot \mathbf{M}_{r,\frac{q}{p}}(z)\,{\rm d}A_{\alpha}(z).
\end{align*}
Clearly, the integral over $\Big\{|z|\leq \delta\Big\}$ tends to 0, and 
\begin{align*}
\int_{|z|>\delta}|f_n(z)|^p\cdot \mathbf{M}_{r,\frac{q}{p}}(z)\,{\rm d}A_{\alpha}(z)\leq \sup_{|z|>\delta}\mathbf{M}_{r,\frac{q}{p}}(z)\cdot \|f_n\|_p^p\lesssim \varepsilon.
\end{align*}
Therefore,
\begin{equation*}
\limsup\limits_{n\to \infty}\big\|(C_{\varphi_1}-C_{\varphi_2}-C_{\varphi_3})f_n\big\|_q^q\lesssim \varepsilon,\quad \forall \varepsilon>0.
\end{equation*}
By Lemma \ref{lemma2.5}, this means that $C_{\varphi_1}-C_{\varphi_2}-C_{\varphi_3}: A_{\alpha}^p(\mathbb{D})\to A_{\alpha}^q(\mathbb{D})$ is compact. The proof is complete.
\end{proof}

We next turn to the case $0<q<p<\infty$. 

\begin{proof}[{\bf Proof of Theorem 1.3 (2) }] 
It is obvious that $(ii)\Rightarrow (i)$. The equivalence of $(iii)$ and $(iv)$ follows directly from Lemma \ref{lemma2.7}. We will complete the proof by showing that $(i)\Rightarrow(iii)$ and $(iii)\Rightarrow(ii)$.

$(i)\Rightarrow(iii)$: Assume $C_{\varphi_1}-C_{\varphi_2}-C_{\varphi_3}: A_{\alpha}^p(\mathbb{D})\to A_{\alpha}^q(\mathbb{D})$ is bounded and $p>q$. By Theorem \ref{theorem3.1}, $\omega_{\varphi_1,q}$ is a $(p,q)$-Carleson measure. Given $r>0$, let $\{\lambda_j\}$ be an $r$-lattice in the Bergman metric. First, taking $(a_1,a_2,a_3)=(1,-1,-1)$ and combining \eqref{equa3.16}, \eqref{equa3.18}, \eqref{equa3.20} and \eqref{equa3.21}, we obtain
\begin{equation*}
\sum_{j=1}^{\infty}\Bigg(\frac{\int_{D_{\varphi_1}(\lambda_j,2r)}\left|\frac{\varphi_2(w)-\varphi_1(w)}{1-\overline{\lambda}_j\varphi_3(w)}\right|^q\big|Q_{\lambda_j}^{1,2}(w)\big|^{(N+1)q}\,{\rm d}A_{\alpha}(w)}{(1-|\lambda_j|^2)^{q(2+\alpha)/p}}\Bigg)^{\frac{p}{p-q}}<\infty.
\end{equation*}
Similarly, rewriting the sum as $-C_{\varphi_2}+C_{\varphi_1}-C_{\varphi_3}$, we get
\begin{equation}\label{equa5.11}
\sum_{j=1}^{\infty}\Bigg(\frac{\int_{D_{\varphi_2}(\lambda_j,2r)}\left|\frac{\varphi_1(w)-\varphi_2(w)}{1-\overline{\lambda}_j\varphi_3(w)}\right|^q\big|Q_{\lambda_j}^{2,1}(w)\big|^{(N+1)q}\,{\rm d}A_{\alpha}(w)}{(1-|\lambda_j|^2)^{q(2+\alpha)/p}}\Bigg)^{\frac{p}{p-q}}<\infty.
\end{equation}
If $w\in D_{\varphi_2}(\lambda_j,2r)\cap G_{2,r}$, then by \eqref{equa2.2} and \eqref{equa2.3},
\begin{equation*}
\left|\frac{\varphi_1(w)-\varphi_2(w)}{1-\overline{\lambda}_j\varphi_3(w)}\right|\cdot \big|Q_{\lambda_j}^{2,1}(w)\big|^{N+1}\simeq \rho_{1,2}(w).
\end{equation*}
This, together with \eqref{equa5.11}, shows that
\begin{equation}\label{equa5.12}
\sum_{j=1}^{\infty}\Bigg(\frac{\int_{D_{\varphi_2}(\lambda_j,2r)\cap G_{2,r}}\rho_{1,2}^q(w)\,{\rm d}A_{\alpha}(w)}{(1-|\lambda_j|^2)^{q(2+\alpha)/p}}\Bigg)^{\frac{p}{p-q}}<\infty.
\end{equation}

On the other hand, rewriting the sum as $-C_{\varphi_2}-C_{\varphi_3}+C_{\varphi_1}$, relabeling the symbols and proceeding as in the proof of \eqref{equa3.18} and \eqref{equa3.22}, we obtain
\begin{equation*}
\sum_{j=1}^{\infty}\Bigg(\frac{\int_{D_{\varphi_2}(\lambda_j,2r)}\rho_{2,1}^q(w)\left[\rho_{2,1}^q(w)+\rho_{2,3}^q(w)\right]\,{\rm d}A_{\alpha}(w)}{(1-|\lambda_j|^2)^{q(2+\alpha)/p}}\Bigg)^{\frac{p}{p-q}}<\infty.
\end{equation*}
It follows immediately that 
\begin{equation}\label{equa5.13}
\sum_{j=1}^{\infty}\Bigg(\frac{\int_{D_{\varphi_2}(\lambda_j,2r)\backslash G_{2,r}}\rho_{2,1}^q(w)\,{\rm d}A_{\alpha}(w)}{(1-|\lambda_j|^2)^{q(2+\alpha)/p}}\Bigg)^{\frac{p}{p-q}}<\infty.
\end{equation}
Combining \eqref{equa5.12} and \eqref{equa5.13}, we get
\begin{equation}\label{equa5.14}
\sum_{j=1}^{\infty}\Bigg(\frac{\int_{D_{\varphi_2}(\lambda_j,2r)}\rho_{1,2}^q(w)\,{\rm d}A_{\alpha}(w)}{(1-|\lambda_j|^2)^{q(2+\alpha)/p}}\Bigg)^{\frac{p}{p-q}}<\infty.
\end{equation}
Then proceeding as the proof of \eqref{equa3.19}, we obtain
\begin{equation}\label{equa5.15}
\int_{\mathbb{D}}\Bigg(\frac{\int_{D_{\varphi_2}(z,r)}\rho_{1,2}^q(w)\,{\rm d}A_{\alpha}(w)}{(1-|z|^2)^{2+\alpha}}\Bigg)^{\frac{p}{p-q}}{\rm d}A_{\alpha}(z)<\infty.
\end{equation}
By Lemma \ref{lemma2.7}, this shows that $\mu_{\varphi_2,q}^{2,1}$ is a $(p,q)$-Carleson measure. Similarly, $\mu_{\varphi_3,q}^{3,1}$ is also a $(p,q)$-Carleson measure.

Moreover, rewriting the sum as $-C_{\varphi_2}+C_{\varphi_1}-C_{\varphi_3}$, interchanging the roles of $\varphi_1$ and $\varphi_2$, then proceeding as \eqref{equa3.13}, we obtain
\begin{equation}\label{equa5.16}
\sum_{j=1}^{\infty}\Bigg(\frac{\int_{D_{\varphi_2}(\lambda_j,2r)}\left|-1+\big[Q_{\lambda_j}^{2,1}(z)\big]^N-\big[Q_{\lambda_j}^{2,3}(z)\big]^N\right|^q{\rm d}A_{\alpha}(z)}{(1-|\lambda_j|^2)^{q(2+\alpha)/p}}\Bigg)^{\frac{p}{p-q}}<\infty.
\end{equation}
On the set $D_{\varphi_2}(\lambda_j,2r)\cap B_{r}^{2,3}$, 
\[
    \left|1-(Q_{\lambda_j}^{2,1})^N\right|\lesssim \rho_{1,2}\quad \text{and}\quad \big|Q_{\lambda_j}^{2,3}\big|\simeq 1.
\]
So combining \eqref{equa5.14} and \eqref{equa5.16}, we obtain
\begin{equation*}
\sum_{j=1}^{\infty}\left(\frac{\int_{D_{\varphi_2}(\lambda_j,2r)}\chi_{B_r^{2,3}}(z)\,{\rm d}A_{\alpha}(z)}{(1-|\lambda_j|^2)^{q(2+\alpha)/p}}\right)^{\frac{p}{p-q}}<\infty.
\end{equation*}
Modifying the argument as \eqref{equa3.19} again yields that
\begin{equation*}
\int_{\mathbb{D}}\left(\frac{\int_{D_{\varphi_2}(z,r)}\chi_{B_{r}^{2,3}}(w)\,{\rm d}A_{\alpha}(w)}{(1-|z|^2)^{2+\alpha}}\right)^{\frac{p}{p-q}}{\rm d}A_{\alpha}(z)<\infty,
\end{equation*}
which shows that $\tau_{\varphi_2,r}^{2,3}$ is a $(p,q)$-Carleson measure by Lemma \ref{lemma2.7}. Similarly, $\tau_{\varphi_3,r}^{2,3}$ is also a $(p,q)$-Carleson measure.

$(iii)\Rightarrow (ii)$: Given $r>0$, assume $\omega_{\varphi_1,q}$, $\nu_{\varphi_2,q}^{2,1}$, $\nu_{\varphi_3,q}^{3,1}$, $\tau_{\varphi_2,r}^{2,3}$ and $\tau_{\varphi_3,r}^{2,3}$ are all $(p,q)$-Carleson measures. By Lemma \ref{lemma2.7}, for any $\varepsilon>0$, there exists $\delta>0$ such that 
\begin{equation*}
\left(\int_{|z|>\delta}\mathbf{M}_r(z)^{\frac{p}{p-q}}\,{\rm d}A_{\alpha}(z)\right)^{\frac{p-q}{p}}<\varepsilon.
\end{equation*}
Let $\{f_n\}$ be any bounded sequence in $A_{\alpha}^p(\mathbb{D})$ that converges to 0 uniformly on compact subsets of $\mathbb{D}$. By \eqref{equa5.10}, we have
\begin{equation*}
\begin{split}
\big\|(C_{\varphi_1}-C_{\varphi_2}-C_{\varphi_3})f_n\big\|_q^q\lesssim \left(\int_{|z|\leq \delta}+\int_{|z|>\delta}\right)\big|f_n(z)\big|^q\cdot \mathbf{M}_r(z)\,{\rm d}A_{\alpha}(z).
\end{split}
\end{equation*}
Clearly, the integral over the set $\big\{|z|\leq \delta\big\}$ tends to 0. Moreover, by H${\rm \ddot{o}}$lder's inequality, we obtain
\begin{equation*}
\begin{split}
&\quad \int_{|z|>\delta}|f_n(z)|^q\cdot\mathbf{M}_r(z)\,{\rm d}A_{\alpha}(z)\\
&\leq \left(\int_{\mathbb{D}}|f_n(z)|^p\,{\rm d}A_{\alpha}(z)\right)^{\frac{q}{p}}\cdot \left(\int_{|z|>\delta}\mathbf{M}_r(z)^{\frac{p}{p-q}}\,{\rm d}A_{\alpha}(z)\right)^{\frac{p-q}{p}}\lesssim \varepsilon.
\end{split}
\end{equation*}
Consequently, 
\[
    \lim\limits_{n\to\infty}\big\|(C_{\varphi_1}-C_{\varphi_2}-C_{\varphi_3})f_n\big\|_q^q\lesssim \varepsilon,\quad \forall \varepsilon>0.
\]
This establishes the compactness of $C_{\varphi_1}-C_{\varphi_2}-C_{\varphi_3}$ from $A_{\alpha}^p(\mathbb{D})$ to $A_{\alpha}^q(\mathbb{D})$.
\end{proof}

We proceed to the proof of Theorem \ref{theorem1.4}.

\begin{proof}[{\bf Proof of Theorem 1.4}]
The proof is similar to that in Theorem \ref{theorem1.2}. For completeness, we provide the details.

{\it Sufficiency}: Denote $T:=C_{\varphi_1}-C_{\varphi_2}-C_{\varphi_3}$. For any $f\in A_{\alpha}^2(\mathbb{D})$, by \eqref{equa5.10}, we get 
\begin{equation}\label{equa5.17}
\langle T^*Tf,f\rangle=\|Tf\|_2^2\lesssim \int_{\mathbb{D}}|f(z)|^2\cdot \mathcal{M}_r(\omega_{\varphi_1,2}+\nu_{\varphi_2,2}^{2,1}+\nu_{\varphi_3,2}^{3,1}+\tau_{\varphi_2,r}^{2,3}+\tau_{\varphi_3,r}^{2,3})(z)\,{\rm d}A_{\alpha}(z).
\end{equation}
Let ${\rm d}\mu=\mathcal{M}_r(\omega_{\varphi_1,2}+\nu_{\varphi_2,2}^{2,1}+\nu_{\varphi_3,2}^{3,1}+\tau_{\varphi_2,r}^{2,3}+\tau_{\varphi_3,r}^{2,3})\,{\rm d}A_{\alpha}$, \eqref{equa5.17} shows that $T^*T\lesssim T_{\mu}$. By Lemma \ref{lemma2.8}, the assumption in Theorem \ref{theorem1.4} implies that $T_{\mu}\in \mathcal{S}_{\frac{p}{2}}(A_{\alpha}^2)$. Then $T^*T\in\mathcal{S}_{\frac{p}{2}}(A_{\alpha}^2)$ and $T\in \mathcal{S}_p(A_{\alpha}^2)$.

{\it Necessity}: Assume $T=C_{\varphi_1}-C_{\varphi_2}-C_{\varphi_3}\in\mathcal{S}_p(A_{\alpha}^2)$ and $p\geq 1$. Given $r>0$, from the proof of Theorem \ref{theorem3.1} and item (1) in Theorem \ref{theorem1.3}, we conclude that
\begin{equation}\label{equa5.18}
\mathcal{M}_{2r}(\omega_{\varphi_1,2}+\nu_{\varphi_2,2}^{2,1}+\nu_{\varphi_3,2}^{3,1}+\tau_{\varphi_2,r}^{2,3}+\tau_{\varphi_3,r}^{2,3})(z)\lesssim \sum_{i=0}^2\sum_{j=1}^3\left\|\mathbf{1}_{D_{\varphi_j}(z,2r)}Tf_{z,N,2}^{[i]}\right\|_2^2.
\end{equation}
Let $\{\lambda_j\}$ be an $r$-lattice in the Bergman metric. By \eqref{equa4.11} and \eqref{equa5.18}, we obtain
\begin{equation*}
\sum_{j=1}^{\infty}\left[\mathcal{M}_{2r}(\omega_{\varphi_1,2}+\nu_{\varphi_2,2}^{2,1}+\nu_{\varphi_3,2}^{3,1}+\tau_{\varphi_2,r}^{2,3}+\tau_{\varphi_3,r}^{2,3})(\lambda_j)\right]^{p/2}<\infty.
\end{equation*}
Consequently, using \eqref{equa2.1} and \eqref{equa2.2}, we obtain
\begin{equation*}
\begin{split}
&\quad\int_{\mathbb{D}}\left[\mathcal{M}_r(\omega_{\varphi_1,2}+\nu_{\varphi_2,2}^{2,1}+\nu_{\varphi_3,2}^{3,1}+\tau_{\varphi_2,r}^{2,3}+\tau_{\varphi_3,r}^{2,3})(z)\right]^{p/2}\,{\rm d}\lambda(z)\\
&\leq \sum_{j=1}^{\infty}\int_{D(\lambda_j,r)}\left[\mathcal{M}_{r}(\omega_{\varphi_1,2}+\nu_{\varphi_2,2}^{2,1}+\nu_{\varphi_3,2}^{3,1}+\tau_{\varphi_2,r}^{2,3}+\tau_{\varphi_3,r}^{2,3})(z)\right]^{p/2}\,{\rm d}\lambda(z)\\
&\lesssim \sum_{j=1}^{\infty}\left[\mathcal{M}_{2r}(\omega_{\varphi_1,2}+\nu_{\varphi_2,2}^{2,1}+\nu_{\varphi_3,2}^{3,1}+\tau_{\varphi_2,r}^{2,3}+\tau_{\varphi_3,r}^{2,3})(\lambda_j)\right]^{p/2}<\infty,
\end{split}
\end{equation*}
i.e. $\mathcal{M}_r(\omega_{\varphi_1,2}+\nu_{\varphi_2,2}^{2,1}+\nu_{\varphi_3,2}^{3,1}+\tau_{\varphi_2,r}^{2,3}+\tau_{\varphi_3,r}^{2,3})\in L^{p/2}(\mathbb{D},{\rm d}\lambda)$. The proof is now complete.
\end{proof}

\section{Remaining cases}

In this section, we consider the remaining two cases in the introduction.
\begin{itemize}
\item[(A)] $C_{\varphi_1}-C_{\varphi_2}+bC_{\varphi_3}$ with $b\neq \pm 1$;
\item[(B)] $a_1C_{\varphi_1}+a_2C_{\varphi_2}+a_3C_{\varphi_3}$ with $a_1+a_2+a_3\neq 0$ and $a_i+a_j\neq 0$ when $i\neq j$.
\end{itemize}

We begin with the case (A).

\begin{theorem}\label{theorem6.1}
Let $\alpha>-1$, $0<p,q<\infty$ and $b\neq \pm 1$. Suppose $\varphi_1, \varphi_2, \varphi_3\in S(\mathbb{D})$. Then $C_{\varphi_1}-C_{\varphi_2}+bC_{\varphi_3}: A_{\alpha}^p(\mathbb{D})\to A_{\alpha}^q(\mathbb{D})$ is bounded (compact, resp.) if and only if the difference $C_{\varphi_1}-C_{\varphi_2}: A_{\alpha}^p(\mathbb{D})\to A_{\alpha}^q(\mathbb{D})$ and the operator $C_{\varphi_3}: A_{\alpha}^p(\mathbb{D})\to A_{\alpha}^q(\mathbb{D})$ are all bounded (compact, resp.).
\end{theorem}

\begin{proof}
The sufficiency is trivial. We only need to prove the necessity.

Assume $C_{\varphi_1}-C_{\varphi_2}+bC_{\varphi_3}: A_{\alpha}^p(\mathbb{D})\to A_{\alpha}^q(\mathbb{D})$ is bounded. By Theorem \ref{theorem3.1}, $\omega_{\varphi_1,q}$ and $\mu_{\varphi_1,q}^{1,2}$ are $(p,q)$-Carleson measures, since $a_1+a_3=1+b\neq 0$. We divide the proof into two cases: $p\leq q$ and $p>q$.

If $p\leq q$, by Lemma \ref{lemma2.7},
\begin{equation}\label{equa6.1}
\sup_{z\in\mathbb{D}}\frac{\int_{D_{\varphi_1}(z,r)}\rho_{1,2}^q(w)\left[\rho_{1,2}^q(w)+\rho_{1,3}^q(w)\right]\,{\rm d}A_{\alpha}(w)}{(1-|z|^2)^{q(2+\alpha)/p}}<\infty.
\end{equation}
And by \eqref{equa3.2}, we have
\begin{equation}\label{equa6.2}
\begin{split}
&\quad \sup_{z\in\mathbb{D}}\frac{\int_{D_{\varphi_1}(z,r)}\left|1-\big[Q_z^{1,2}(w)\big]^N+b\big[Q_z^{1,3}(w)\big]^N\right|^q\,{\rm d}A_{\alpha}(w)}{(1-|z|^2)^{q(2+\alpha)/p}}\\
&\lesssim \sup_{z\in\mathbb{D}}\left\|(C_{\varphi_1}-C_{\varphi_2}+bC_{\varphi_3})f_{z,N,p}^{[0]}\right\|_q^q<\infty.
\end{split}
\end{equation}
Note that 
$1-\big[Q_z^{1,2}(w)\big]^N+b\big[Q_z^{1,3}(w)\big]^N=1-\big[Q_z^{1,2}(w)\big]^N+b\left(\big[Q_z^{1,3}(w)\big]^N-1\right)+b$, and by \eqref{equa2.3}, on the set $D_{\varphi_1}(z,r)$,
\[
    \left|1-(Q_z^{1,2})^N\right|\lesssim \rho_{1,2},\quad \left|1-(Q_z^{1,3})^N\right|\lesssim \rho_{1,3}.
\]
This, together with \eqref{equa6.1} and \eqref{equa6.2}, implies that
\[
    \sup_{z\in\mathbb{D}}\frac{\int_{D_{\varphi_1}(z,r)}\rho_{1,2}^q(w)\,{\rm d}A_{\alpha}(w)}{(1-|z|^2)^{q(2+\alpha)/p}}<\infty,
\]
which shows that $\nu_{\varphi_1,q}^{1,2}$ is a $(p,q)$-Carleson measure. Similarly, $\nu_{\varphi_2,q}^{1,2}$ is also a $(p,q)$-Carleson measure. Hence, by Corollary \ref{corollary4.8}, $C_{\varphi_1}-C_{\varphi_2}: A_{\alpha}^p(\mathbb{D})\to A_{\alpha}^q(\mathbb{D})$ is bounded. Then so is $C_{\varphi_3}$.

If $p>q$, let $\{\lambda_j\}$ be an $r$-lattice in the Bergman metric. By \eqref{equa3.13}, 
\begin{equation}\label{equa6.3}
\sum_{j=1}^{\infty}\left(\frac{\int_{D_{\varphi_1}(\lambda_j,2r)}\left|1-\big[Q_{\lambda_j}^{1,2}(z)\big]^N+b\big[Q_{\lambda_j}^{1,3}(z)\big]^N\right|^q\,{\rm d}A_{\alpha}(z)}{(1-|\lambda_j|^2)^{q(2+\alpha)/p}}\right)^{\frac{p}{p-q}}<\infty.
\end{equation}
Since $a_1+a_3=1+b\neq 0$, proceeding as in the proof of\eqref{equa3.22}, we get
\begin{equation}\label{equa6.4}
\sum_{j=1}^{\infty}\left(\frac{\int_{D_{\varphi_1}(\lambda_j,2r)}\rho_{1,2}^{2q}(w)\,{\rm d}A_{\alpha}(w)}{(1-|\lambda_j|^2)^{q(2+\alpha)/p}}\right)^{\frac{p}{p-q}}<\infty.
\end{equation}
By \eqref{equa2.3}, on the set $D_{\varphi_1}(\lambda_j,2r)$, 
\[
    \left|1-(Q_{\lambda_j}^{1,2})^N\right|\lesssim \rho_{1,2},\quad \left|1-(Q_{\lambda_j}^{1,3})^N\right|\lesssim \rho_{1,3}.
\]
So combining \eqref{equa6.3}, \eqref{equa6.4} and \eqref{equa3.18}, we obtain
\begin{equation*}
\sum_{j=1}^{\infty}\left(\frac{\int_{D_{\varphi_1}(\lambda_j,2r)}\rho_{1,2}^q(w)\,{\rm d}A_{\alpha}(w)}{(1-|\lambda_j|^2)^{q(2+\alpha)/p}}\right)^{\frac{p}{p-q}}<\infty.
\end{equation*}
Then modifying the argument as \eqref{equa3.19} yields that
\begin{equation*}
\int_{\mathbb{D}}\left(\frac{\int_{D_{\varphi_1}(z,r)}\rho_{1,2}^q(w)\,{\rm d}A_{\alpha}(w)}{(1-|z|^2)^{2+\alpha}}\right)^{\frac{p}{p-q}}\,{\rm d}A_{\alpha}(z)<\infty,
\end{equation*}
which means that $\nu_{\varphi_1,q}^{1,2}$ is a $(p,q)$-Carleson measure. Similarly, $\nu_{\varphi_2,q}^{1,2}$ is also a $(p,q)$-Carleson measure. By Corollary \ref{corollary4.8}, $C_{\varphi_1}-C_{\varphi_2}$ is bounded from $A_{\alpha}^p(\mathbb{D})$ to $A_{\alpha}^q(\mathbb{D})$, then so is $C_{\varphi_3}$.

The proof for the compactness part is just a modification, we omit the routine details.
\end{proof}

\begin{theorem}\label{theorem6.2}
Let $\alpha>-1$, $p\geq 1$ and $b\neq \pm 1$. Suppose $\varphi_1,\varphi_2,\varphi_3\in S(\mathbb{D})$. Then $C_{\varphi_1}-C_{\varphi_2}+bC_{\varphi_3}\in \mathcal{S}_p(A_{\alpha}^2)$ if and only if both $C_{\varphi_1}-C_{\varphi_2}$ and $C_{\varphi_3}$ belong to $\mathcal{S}_p(A_{\alpha}^2)$.
\end{theorem}

\begin{proof}
We only need to prove the necessity. From the proof of Theorem \ref{theorem6.1} for the case $p\leq q$, we conclude that
\begin{equation*}
\mathcal{M}_{2r}(\nu_{\varphi_1,2}^{1,2}+\nu_{\varphi_2,2}^{1,2})(z)\lesssim \sum_{i=0}^2\sum_{j=1}^3\left\|\mathbf{1}_{D_{\varphi_j}(z,2r)}(C_{\varphi_1}-C_{\varphi_2}+bC_{\varphi_3})f_{z,N,2}^{[i]}\right\|_2^2.
\end{equation*}
Then proceeding as in the proof of Theorems \ref{theorem1.2} and \ref{theorem1.4}, 
\[
    \mathcal{M}_r(\nu_{\varphi_1,2}^{1,2}+\nu_{\varphi_2,2}^{1,2})\in L^{p/2}(\mathbb{D},{\rm d}\lambda).
\]
By Corollary \ref{corollary4.8}, $C_{\varphi_1}-C_{\varphi_2}\in \mathcal{S}_p(A_{\alpha}^2)$, then so is $C_{\varphi_3}$.
\end{proof}

We proceed to consider the case (B).

\begin{theorem}\label{theorem6.3}
Let $\alpha>-1$, $0<p,q<\infty$ and $a_1,a_2,a_3\in\mathbb{C}\backslash\{0\}$ with $a_1+a_2+a_3\neq 0$ and $a_i+a_j\neq 0$ when $i\neq j$. Suppose $\varphi_1, \varphi_2, \varphi_3\in S(\mathbb{D})$. Then $a_1C_{\varphi_1}+a_2C_{\varphi_2}+a_3C_{\varphi_3}: A_{\alpha}^p(\mathbb{D})\to A_{\alpha}^q(\mathbb{D})$ is bounded (compact, resp.) if and only if each $C_{\varphi_i}: A_{\alpha}^p(\mathbb{D})\to A_{\alpha}^q(\mathbb{D})$, $i=1,2, 3$, is bounded (compact, resp.).
\end{theorem}

\begin{proof}
We only need to prove the necessity. Assume $a_1C_{\varphi_1}+a_2C_{\varphi_2}+a_3C_{\varphi_3}: A_{\alpha}^p(\mathbb{D})\to A_{\alpha}^q(\mathbb{D})$ is bounded. The proof is divided into two cases: $p\leq q$ and $p>q$.

If $p\leq q$, first, we note that
\begin{equation*}
\begin{split}
    &\quad a_1+a_2\big[Q_z^{1,2}(w)\big]^N+a_3\big[Q_z^{1,3}(w)\big]^N\\
    &=a_1+a_2+a_3+a_2\left(\big[Q_z^{1,2}(w)\big]^N-1\right)+a_3\left(\big[Q_z^{1,3}(w)\big]^N-1\right).
\end{split}   
\end{equation*}
By \eqref{equa2.3}, when $w\in D_{\varphi_1}(z,r)$,
\begin{equation*}
\left|\big[Q_z^{1,2}(w)\big]^N-1\right|\lesssim \rho_{1,2}(w),\quad \left|\big[Q_z^{1,3}(w)\big]^N-1\right|\lesssim \rho_{1,3}(w)
\end{equation*}
Since $a_1+a_2+a_3\neq 0$, we combine \eqref{equa3.2}, \eqref{equa3.8} and \eqref{equa3.011} to obtain
\begin{equation*}
\sup_{z\in\mathbb{D}}\frac{\int_{D_{\varphi_1}(z,r)}\rho_{1,3}^q(w)\,{\rm d}A_{\alpha}(w)}{(1-|z|^2)^{q(2+\alpha)/p}}<\infty.
\end{equation*}
This means that $\nu_{\varphi_1,q}^{1,3}$ is a $(p,q)$-Carleson measure. Similarly, $\nu_{\varphi_3,q}^{1,3}$ is also a $(p,q)$-Carleson measure. By Corollary \ref{corollary4.8}, $C_{\varphi_1}-C_{\varphi_3}: A_{\alpha}^p(\mathbb{D})\to A_{\alpha}^q(\mathbb{D})$ is bounded. Similarly, $C_{\varphi_2}-C_{\varphi_3}: A_{\alpha}^p(\mathbb{D})\to A_{\alpha}^q(\mathbb{D})$ is also bounded. Since 
\begin{align*}
    &\quad a_1C_{\varphi_1}+a_2C_{\varphi_2}+a_3C_{\varphi_3}\\
    &=a_1(C_{\varphi_1}-C_{\varphi_3})+(a_3+a_1)(C_{\varphi_3}-C_{\varphi_2})+(a_1+a_2+a_3)C_{\varphi_2}.
\end{align*}
It follows that $C_{\varphi_2}$ is bounded from $A_{\alpha}^p(\mathbb{D})$ to $A_{\alpha}^q(\mathbb{D})$. Then so are $C_{\varphi_1}$ and $C_{\varphi_3}$.

If $p>q$, let $\{\lambda_j\}$ be an $r$-lattice in the Bergman metric. Combining \eqref{equa3.13}, \eqref{equa3.18} and \eqref{equa3.22}, a similar argument to that for the case $p\leq q$ yields that
\begin{equation*}
\sum_{j=1}^{\infty}\left(\frac{\int_{D_{\varphi_1}(\lambda_j,2r)}\rho_{1,3}^q(w)\,{\rm d}A_{\alpha}(w)}{(1-|\lambda_j|^2)^{q(2+\alpha)/p}}\right)^{\frac{p}{p-q}}<\infty.
\end{equation*}
Proceeding as \eqref{equa3.19}, we get $\nu_{\varphi_1,q}^{1,3}$ is a $(p,q)$-Carleson measure. Similarly, $\nu_{\varphi_3,q}^{1,3}$ is also a $(p,q)$-Carleson measure. By Corollary \ref{corollary4.8}, $C_{\varphi_1}-C_{\varphi_3}: A_{\alpha}^p(\mathbb{D})\to A_{\alpha}^q(\mathbb{D})$ is bounded. Then through an argument similar to that for the case $p\leq q$, we get each $C_{\varphi_i}: A_{\alpha}^p(\mathbb{D})\to A_{\alpha}^q(\mathbb{D})$, $i=1,2,3$, is bounded.

The proof for the compactness part is just a modification, we omit the routine details.
\end{proof}

\begin{theorem}\label{theorem6.4}
Let $\alpha>-1$, $p\geq 1$ and $a_1, a_2, a_3\in \mathbb{C}\backslash\{0\}$ with $a_1+a_2+a_3\neq 0$ and $a_i+a_j\neq 0$ when $i\neq j$. Suppose $\varphi_1, \varphi_2, \varphi_3\in S(\mathbb{D})$. Then $a_1C_{\varphi_1}+a_2C_{\varphi_2}+a_3C_{\varphi_3}\in \mathcal{S}_p(A_{\alpha}^2)$ if and only if $C_{\varphi_i}\in \mathcal{S}_p(A_{\alpha}^2)$ for each $i=1, 2, 3$.
\end{theorem}

\begin{proof}
By arguments similar to those in the proofs of Theorems \ref{theorem6.3} and \ref{theorem6.2}, we get $C_{\varphi_i}-C_{\varphi_j}\in \mathcal{S}_p(A_{\alpha}^2)$ whenever $i\neq j$. Then it follows that $C_{\varphi_i}\in \mathcal{S}_p(A_{\alpha}^2)$ for each $i=1,2,3$.
\end{proof}

% ------------------------------------------------------------------------

\noindent{\bf Acknowledgment}
Hu was supported in part by the National Natural Science Foundation of China (Grant No. 12501158) and Henan Postdoctoral Foundation (Grant No. HN2026015). Tong was supported in part by the National Natural Science Foundation of China (Grant No. 12411530045). Yang was supported in part by the National Natural Science Foundation of China (Grant No. 12501103). Zhou was supported in part by the National Natural Science Foundation of China (Grant No. 12571088).\\

\noindent{\bf Declaration}
The authors declare that they have no conflicts of interest. No data was used for the research described in this article.




%\endinput
\end{document}